\documentclass[12pt]{article}

\usepackage{amsmath,amssymb,amsthm,mathtools,bbm}
\usepackage{amsfonts}
\usepackage{bigints}
\usepackage{enumerate}
\usepackage{hyperref}
\usepackage{mathtools}
\usepackage[nottoc,numbib]{tocbibind}

\DeclareMathOperator{\inte}{int}

\newcommand{\R}{\mathbb{R}}
\newcommand{\N}{\mathbb{N}}

\newcommand{\dimh}{\dim_{\mathrm H}}
\newcommand{\dimlh}{\underline{\dim}_{\mathrm H}}
\newcommand{\dime}{\dim_{\mathrm e}}

\newcommand{\cF}{\mathcal F}
\newcommand{\cP}{\mathcal P}
\newcommand{\cB}{\mathcal B}
\newcommand{\cG}{\mathcal G}
\newcommand{\cQ}{\mathcal Q}
\newcommand{\cE}{\mathcal E}
\newcommand{\cM}{\mathcal M}

\newcommand{\tbu}{\mathbf{u}}

\newcommand{\esssup}{\operatorname*{ess\,sup}}
\newcommand{\essinf}{\operatorname*{ess\,inf}}

\begin{document}

\newcommand{\A}{\mbox{${{{\cal A}}}$}}


\author{Attila Losonczi}
\title{Lower semicontinuity of dimension and projection entropy for shift-invariant measures}

\date{}

\newtheorem{thm}{\qquad Theorem}[section]
\newtheorem{prp}[thm]{\qquad Proposition}
\newtheorem{lem}[thm]{\qquad Lemma}
\newtheorem{cor}[thm]{\qquad Corollary}
\newtheorem{rem}[thm]{\qquad Remark}
\newtheorem{ex}[thm]{\qquad Example}
\newtheorem{prb}[thm]{\qquad Problem}
\newtheorem{df}[thm]{\qquad Definition}
\newtheorem{fact}[thm]{Fact}

\maketitle

\begin{abstract}
Let $\mu$ be a shift-invariant probability measure on
the one-sided full shift. We prove that its projection
entropy and the Hausdorff and entropy dimensions of its
projection are lower semicontinuous as a $C^{1+\theta}$
conformal iterated function system on the real line
varies in the $C^1$ topology. We impose no separation
condition and do not assume ergodicity. Without
shift-invariance, lower semicontinuity of Hausdorff
dimension can fail even for homogeneous self-similar
systems.

For shift-invariant ergodic measures, we give a sharp
bound on the possible drop in projected Hausdorff
dimension under $C^1$ convergence of the systems and
weak convergence of the measures. The bound depends
on the loss of symbolic entropy and yields joint lower
semicontinuity for invariant Gibbs measures under
uniform convergence of the potentials.

For arbitrary shift-invariant measures, we express the
lower Hausdorff dimension, entropy dimension and
Hausdorff dimension of the projection as the essential
infimum, mean and essential supremum of the dimensions
of the projected ergodic components. When all derivative
moduli are strictly less than $1/2$, we obtain a single
dense $G_\delta$ set of systems in the $C^1$ topology
on which the entropy-to-Lyapunov ratio, truncated at one,
gives the projected Hausdorff dimension for all
shift-invariant ergodic measures simultaneously.
\end{abstract}

\begingroup
\renewcommand{\thefootnote}{}
\endgroup


\section{Introduction}\label{sec:intro}
Let $\cF=(f_1,\ldots,f_m)$ be a conformal iterated function system
(IFS) on a compact interval $I\subset\R$, and let
$\Pi_\cF:\Sigma\to I$ be its coding map, where
$\Sigma=\{1,\ldots,m\}^{\N}$. Given a Borel probability measure
$\mu$ on $\Sigma$, write
\[
\nu_{\cF,\mu}=(\Pi_\cF)_*\mu.
\]
We study how the Hausdorff dimension of $\nu_{\cF,\mu}$ changes
under perturbations of $\cF$. In particular, if $\cF_i\to\cF$ in
$C^1$, under what assumptions on $\mu$ does
\[
\dimh\nu_{\cF,\mu}\leq\liminf_{i\to\infty}\dimh\nu_{\cF_i,\mu}
\]
hold in the presence of arbitrary overlaps?

For self-similar systems and Bernoulli measures, lower
semicontinuity follows from the entropy estimates of Peres and
Solomyak \cite{PeresSolomyak00} and the exact-dimensionality
theorem of Feng and Hu \cite{FengHu09}. See also
\cite[Section~3.7]{BSS23}. In a companion paper
\cite[Theorem~2.4]{LosoncziQB}, we prove lower semicontinuity for
quasi-Bernoulli measures under $C^{1+\theta}$ perturbations of
conformal systems, without assuming shift-invariance.
The quasi-Bernoulli property gives uniform control of the
conditional distributions of the tails of symbolic sequences
given their initial words. For general shift-invariant measures
such control is unavailable.

\paragraph{Lower semicontinuity for a fixed measure.}
Our main results, Theorems~\ref{thm:lsc-hausdorff-non-erg}
and~\ref{thm:lsc-entropy-non-erg}, show that shift-invariance
alone suffices. For every fixed shift-invariant probability
measure $\mu$, the three functions
\[
\cF\mapsto h_{\Pi_\cF}(\sigma,\mu),\qquad
\cF\mapsto\dimh\nu_{\cF,\mu},\qquad
\cF\mapsto\dime\nu_{\cF,\mu}
\]
are lower semicontinuous. Here $h_{\Pi_\cF}(\sigma,\mu)$ denotes
the projection entropy of Feng and Hu \cite{FengHu09}, and
$\dime$ denotes entropy dimension. The maps of each system are
of class $C^{1+\theta}$, but we require only $C^1$ convergence
of the systems. We impose no separation condition.

For ergodic $\mu$, Feng and Hu \cite[Theorem~2.8]{FengHu09}
proved that $\nu_{\cF,\mu}$ is exact-dimensional, with
\[
\dimh\nu_{\cF,\mu}=\frac{h_{\Pi_\cF}(\sigma,\mu)}{\chi_\mu(\cF)},
\]
where $\chi_\mu(\cF)$ is the Lyapunov exponent. Since this
exponent is positive and continuous in $\cF$, it suffices to
establish lower semicontinuity of projection entropy.

Our proof uses the identity
\[
 h_\mu(\sigma)-h_{\Pi_\cF}(\sigma,\mu)
 =\inf_{n\geq1}\frac{1}{n}
 H_\mu(\cP^n\mid\Pi_\cF^{-1}\cB),
\]
where $\cP^n$ is the partition into cylinders of length $n$
and $\cB$ is the Borel $\sigma$-algebra of $\R$. The conditional
entropy measures the uncertainty about the first $n$ symbols
when the projected point is known. The identity follows from
subadditivity and the asymptotic information formula of Feng
and Hu \cite[Proposition~4.10]{FengHu09}. We show that each
finite-block conditional entropy is jointly upper semicontinuous
in the system and the symbolic measure. Taking the infimum
preserves upper semicontinuity.

The proof of subadditivity relies on the shift-invariance of the symbolic measure.
In Example~\ref{ex:noninvariant} we construct an ergodic probability
measure that is not shift-invariant and a family of homogeneous
self-similar systems $\cF_t$, $0<t<1/2$, in which only the
translations vary. The projected Hausdorff dimension is $1/2$
for every rational $t$ and $1$ for Lebesgue almost every $t$.
Thus lower semicontinuity can fail even within this family.

\paragraph{Varying the symbolic measure.}
Suppose that $\cF_i\to\cF$ in $C^1$ and $\mu_i\Rightarrow\mu$,
where all the measures are shift-invariant and ergodic.
Theorem~\ref{thm:lsc-joint} gives the sharp bound
\[
\liminf_{i\to\infty}\dimh\nu_{\cF_i,\mu_i}
\geq\dimh\nu_{\cF,\mu}
-\frac{h_\mu(\sigma)-\liminf_{i\to\infty}h_{\mu_i}(\sigma)}
{\chi_\mu(\cF)}.
\]
The correction term vanishes when $h_{\mu_i}(\sigma)\to h_\mu(\sigma)$.
Weak convergence alone does not suffice, even for
a fixed self-similar system. As an application, we obtain joint
lower semicontinuity for invariant Gibbs measures when the
systems converge in $C^1$ and the H\"older potentials converge
uniformly. The potentials may have different H\"older exponents.

For a fixed system satisfying the asymptotically weak separation
condition, convergence of the symbolic entropies together with
weak convergence gives continuity of the projected Hausdorff
dimension within the class of shift-invariant ergodic measures.
For a fixed self-similar system on the real line, we use the
random walk entropy formula of Kittle and Kogler
\cite{KittleKogler2026} to prove upper semicontinuity within
this class at every Bernoulli measure, without any separation
assumption.

\paragraph{Ergodic components and dimension.}
For a general shift-invariant measure $\mu$, the projection
$\nu_{\cF,\mu}$ need not be exact-dimensional. Let $\tau_\mu$
denote the ergodic decomposition of $\mu$, and write
$D(\eta)=\dimh\nu_{\cF,\eta}$ for each shift-invariant ergodic
measure $\eta$. We show that the local dimension of
$\nu_{\cF,\mu}$ at a point sampled according to $\nu_{\cF,\mu}$
has the same distribution as $D(\eta)$ for $\eta$ sampled
according to $\tau_\mu$. In particular,
\[
\begin{aligned}
\dimlh\nu_{\cF,\mu}&=\essinf_{\eta\sim\tau_\mu}D(\eta),\\
\dime\nu_{\cF,\mu}&=\int_{\cE_\sigma(\Sigma)}D(\eta)\,d\tau_\mu(\eta),\\
\dimh\nu_{\cF,\mu}&=\esssup_{\eta\sim\tau_\mu}D(\eta).
\end{aligned}
\]
The mean and essential supremum formulas allow us to pass
lower semicontinuity from ergodic measures to arbitrary
shift-invariant measures. The three formulas also describe
what happens when we replace $\mu$ by an equivalent
shift-invariant measure. Both Hausdorff dimensions remain
unchanged. If they differ, the possible entropy dimensions
of the projections form exactly the open interval between
them (Proposition~\ref{prp:range}).

\paragraph{A simultaneous generic dimension formula.}
Assume that $|f_i'(x)|<1/2$ for all $i$ and $x\in I$.
For the family obtained by translating the maps independently,
a theorem of B\'ar\'any, Simon and \'Spiewak
\cite[Example~3.8 and Theorem~3.12(1)]{BSS2024} gives
the expected dimension formula simultaneously for all
shift-invariant ergodic measures for almost every sufficiently
small translation parameter. We prove that the set of systems
for which
\[
\dimh\nu_{\cF,\eta}
=\min\left\{1,\frac{h_\eta(\sigma)}{\chi_\eta(\cF)}\right\}
\quad\text{for every }\eta\in\cE_\sigma(\Sigma)
\]
is a dense $G_\delta$ in the relative product $C^1$ topology
(Theorem~\ref{th:gen-dim-form}). The same set is a dense
$G_\delta$ in the product $C^{1+\theta}$ topology.
The simultaneous assertion requires an argument beyond
intersecting the sets obtained for individual measures,
since there are uncountably many ergodic measures.
We characterize failure of the formula by an inequality
involving two upper semicontinuous functions on the product
of the space of systems and the compact space of invariant
measures. This allows us to show that the exceptional systems
form an $F_\sigma$ set.

Consequently, for every system in this dense $G_\delta$
set, the three ergodic decomposition formulas above
remain valid with $D(\eta)$ replaced by
\[
\min\left\{1,\frac{h_\eta(\sigma)}
{\chi_\eta(\cF)}\right\}.
\]
Thus all three dimensions of the projected measure
can be expressed solely in terms of the symbolic
entropies and Lyapunov exponents of the ergodic
components, simultaneously for every shift-invariant
probability measure.

As a consequence, we recover the generic dimension
formula for attractors established by B\'ar\'any,
Simon and Solomyak \cite[Theorem~14.5.5]{BSS23},
\[
\dimh\Lambda_\cF=\min\{1,s(\cF)\},
\]
where $s(\cF)$ is the unique solution of the Bowen
equation. Our approach also yields a slight
strengthening of their result, as the genericity
statement holds in the weaker product $C^1$ topology.

Section~\ref{sec:prelim} introduces the notation and preliminary
results. Section~\ref{sec:ergodic} treats ergodic measures and
the application to Gibbs measures. Section~\ref{sec:continuity}
considers a fixed system. Section~\ref{sec:invariant} establishes
the ergodic decomposition formulas and the lower semicontinuity
results for arbitrary shift-invariant measures.
Section~\ref{sec:generic} proves the generic dimension formulas.

\section{Preliminaries and notation}\label{sec:prelim}
We follow the general notation and terminology of the book of Bárány, Simon and Solomyak \cite{BSS23}.
All measures are Borel probability measures unless otherwise stated.
All logarithms are natural, and \(0\log0=0\). For a bounded
nonempty set \(A\subset\mathbb R\), we write
\(|A|=\operatorname{diam}A\); in particular, \(|I|\) is the length
of an interval \(I\). We use \(\mathbb N=\{1,2,\ldots\}\).

\paragraph{Conformal iterated function systems.}
Fix a nondegenerate compact interval \(I\subset\mathbb R\), an
integer \(m\geq2\), and \(\theta\in(0,1)\). Let \(\Theta(I)\)
be the collection of ordered systems
\(\mathcal F=(f_1,\ldots,f_m)\) satisfying
\[
 f_i\in C^{1+\theta}(I),\qquad
 f_i(I)\subset\operatorname{int}(I),\qquad
 0<|f_i'(x)|<1
 \quad(x\in I,\ 1\leq i\leq m).
\]
Both orientation-preserving and orientation-reversing maps are
allowed. For \(0<\gamma_1<\gamma_2<1\), set
\[
 \Theta_{\gamma_1,\gamma_2}(I)
 =\left\{\mathcal F\in\Theta(I):
 \gamma_1\leq|f_i'(x)|\leq\gamma_2
 \text{ for all }x\in I,\ 1\leq i\leq m\right\}.
\]
We also use the separate notation
\[
 \Theta_{0,1/2}(I)
 =\left\{\mathcal F\in\Theta(I):
 |f_i'(x)|<\tfrac12
 \text{ for all }x\in I,\ 1\leq i\leq m\right\}.
\]
The strict inequality in the last definition is intentional.

We equip \(\Theta_{\gamma_1,\gamma_2}(I)\) with the metric induced by the product \(C^1\) topology, namely, for \(\mathcal F=(f_1,\ldots,f_m)\) and \(\mathcal G=(g_1,\ldots,g_m)\),
\[
d_{C^1}(\mathcal F,\mathcal G)
:=\max_{1\le i\le m}\Bigl(\|f_i-g_i\|_{\infty}+\|f_i'-g_i'\|_{\infty}\Bigr),
\]
where both supremum norms are taken on \(I\). This $C^1$ topology is weaker than the usual $C^{1+\theta}$ topology (used in e.g. \cite[Section~14]{BSS23}).

\paragraph{Symbolic space and coding.}
Let \(\Sigma=\{1,\ldots,m\}^{\mathbb N}$, $\Sigma_n=\{1,\ldots,m\}^n\) for $n\in\N$, and
\(\Sigma_*=\bigcup_{k=0}^\infty\Sigma_k\), where
\(\Sigma_0=\{\emptyset\}\). The left shift is denoted by
\(\sigma\). If \(\mathbf u=u_1\cdots u_k\), then
\(|\mathbf u|=k\), \(\mathbf u^-=u_1\cdots u_{k-1}\) for
\(k\geq1\), and
\[
 [\mathbf u]=\{\omega\in\Sigma:\omega_1=u_1,\ldots,\omega_k=u_k\}.
\]
We write \(\mathbf u\mathbf v\)
for concatenation and \(\omega|_k=\omega_1\cdots\omega_k\) for $\omega\in\Sigma$.

For \(\mathcal F\in\Theta(I)\), define
\[
 f_{\mathbf u}=f_{u_1}\circ\cdots\circ f_{u_k}.
\]
The coding map is
\[
 \Pi_{\mathcal F}(\omega)
 =\lim_{k\to\infty}f_{\omega|_k}(x_0),
 \qquad \omega\in\Sigma,
\]
where \(x_0\in I\) is arbitrary. The limit is independent of
\(x_0\). Its image is the attractor
\(\Lambda_{\mathcal F}=\Pi_{\mathcal F}(\Sigma)\), the unique
nonempty compact set satisfying
\[
 \Lambda_{\mathcal F}=\bigcup_{i=1}^m f_i(\Lambda_{\mathcal F}).
\]
The dependence on \(\mathcal F\) is omitted when it is clear.

A probability measure $\mu$ on $\Sigma$ is
shift-invariant if $\sigma_*\mu=\mu$.
We say that $\mu$ is ergodic if every Borel
set $A\subset\Sigma$ satisfying
$\sigma^{-1}A=A$ has $\mu(A)\in\{0,1\}$.
In particular, we do not include shift-invariance
in the definition of ergodicity.

\paragraph{Entropy.} We follow the notations of \cite{FengHu09}.
For subsets $\mathcal A, \mathcal C$ of $\mathrm{P}(\Sigma)$, both $\widehat{\mathcal A}$ and $\sigma(\mathcal A)$ will denote the $\sigma$-algebra generated by $\mathcal A$, while $\mathcal A\vee\mathcal C$ will denote $\sigma(\mathcal A\cup\mathcal C)$.

For measurable partitions $\xi, \eta$ of $\Sigma$, $\xi\vee\eta$ will denote their common refinement.
For a finite measurable partition $\xi$ of $\Sigma$ and a $\sigma$-algebra $\mathcal A$ the conditional information of $\xi$ given $\mathcal A$
\[\mathbf{I}_\mu(\xi\mid \mathcal A)=-\sum_{A\in\xi}\mathbbm{1}_A\log \mathbf{E}_\mu(\mathbbm{1}_A\mid \mathcal A).\]
The conditional entropy of $\xi$ given $\mathcal A$
\[H_\mu(\xi\mid \mathcal A)=\int\mathbf{I}_\mu(\xi\mid \mathcal A)d\mu
=-\sum_{A\in \xi}\int_A
\log \mathbf{E}_\mu(\mathbbm{1}_A\mid\mathcal A)\,d\mu.\]
For a finite measurable partition $\eta$, we write
$H_\mu(\xi\mid\eta)=H_\mu(\xi\mid\widehat{\eta})$.

We recall the following standard properties of
conditional entropy
\cite[Lemma~4.4]{FengHu09}.
For finite measurable partitions $\xi,\eta$
and $\sigma$-algebras $\mathcal A,\mathcal C$,
\[
H_\mu(\xi\vee\eta\mid\mathcal A)
=H_\mu(\xi\mid\mathcal A)
+H_\mu(\eta\mid\widehat\xi\vee\mathcal A).
\]
In particular,
\[
H_\mu(\xi\mid\eta)
=H_\mu(\xi\vee\eta)-H_\mu(\eta).
\]
Moreover, if $\mathcal A\subseteq\mathcal C$,
then
\[
H_\mu(\xi\mid\mathcal C)
\leq H_\mu(\xi\mid\mathcal A).
\]

For a topological space $X$, let $\cB(X)$ denote the Borel subsets of $X$. Set $\cB=\cB(\R)$. For measure $\mu$ on $\Sigma$ and IFS $\cF=(f_1,\dots,f_m)$ set
\[h_{\Pi_{\cF}}(\sigma,\mu)=H_\mu(\cP\mid\sigma^{-1}\Pi^{-1}_\cF\cB)-H_\mu(\cP\mid\Pi^{-1}_\cF\cB),\]
where $\cP=\{[i]:1\leq i\leq m\}$. We call $h_{\Pi_{\cF}}(\sigma,\mu)$ the projection entropy.

For $n\geq 1$, let $\cP^n=\{[\mathbf u]:\mathbf u\in\Sigma_n\}$
be the partition into cylinders of length $n$. For a shift-invariant
probability measure $\mu$, the measure-theoretic entropy of the shift is
\[
h_\mu(\sigma)
=\lim_{n\to\infty}-\frac{1}{n}
  \sum_{A\in\cP^n}\mu(A)\log\mu(A)
  =\lim_{n\to\infty}\frac1n
H_\mu\!\left(\bigvee_{k=0}^{n-1}\sigma^{-k}\mathcal P\right),
\]
with the convention $0\log 0=0$.

\paragraph{Dimensions of measures.}
For a Borel probability measure $\nu$ on $\R^d$, we define its Hausdorff dimension and lower Hausdorff dimension, respectively, by
\[
\dimh\nu
=\inf\{\dimh A:A\subseteq\R^d
\text{ is Borel and }\nu(A)=1\}
\]
and
\[
\underline{\dim}_{\mathrm H}\nu
=\inf\{\dimh A:A\subseteq\R^d
\text{ is Borel and }\nu(A)>0\}.
\]
The lower local dimension of $\nu$ at $x$ is
\[
\underline d_\nu(x)
=\liminf_{r\to 0^+}
\frac{\log\nu(B(x,r))}{\log r},
\]
with the convention $\log0=-\infty$,
so that $\underline d_\nu(x)=+\infty$
whenever $x\notin\operatorname{supp}\nu$.
If the corresponding limit exists, we denote it
by $d_\nu(x)$.
The measure $\nu$ is called exact-dimensional if
$d_\nu(x)$ exists and is constant for
$\nu$-almost every $x$.

Let $\mathcal D_n$ denote the partition of $\R^d$
into half-open dyadic cubes of side length $2^{-n}$.
For a compactly supported probability measure $\nu$,
its entropy dimension is defined by
\[
\dime\nu
=\lim_{n\to\infty}
\frac{H_\nu(\mathcal D_n)}{n\log2},
\]
provided that the limit exists, where
\[
H_\nu(\mathcal D_n)
=-\sum_{Q\in\mathcal D_n}\nu(Q)\log\nu(Q).
\]

\paragraph{The Feng--Hu dimension formula.}
Let $\mu$ be a shift-invariant ergodic probability measure on $\Sigma$,
and let $\cF$ be a conformal IFS on the real line. By
\cite[Theorem~2.8]{FengHu09}, the measure
$\nu_{\cF}=(\Pi_{\cF})_*\mu$ is exact-dimensional, with almost
everywhere local dimension $h_{\Pi_{\cF}}(\sigma,\mu)/\chi_\mu(\cF)$.
Consequently,
\begin{equation}\label{eq:feng-hu-dimension}
\dimh\nu_{\cF}
=\frac{h_{\Pi_{\cF}}(\sigma,\mu)}{\chi_\mu(\cF)}.
\end{equation}

\paragraph{The variational principle for pressure.}
The variational principle for pressure (\cite[Theorem~9.10]{Walters82}) states that for a continuous potential ${\varphi:\Sigma\to\R}$
\begin{equation}\label{eq:variational-principle}
P(\varphi)=\sup_{\nu\in\mathcal M_\sigma(\Sigma)}\left(h_\nu(\sigma)+\int_\Sigma\varphi\,d\nu\right),
\end{equation}
where $\mathcal M_\sigma(\Sigma)$ is the set of shift-invariant Borel probability measures on $\Sigma$. For a Hölder continuous potential $\varphi$, the variational principle has a unique maximizer, also called the  equilibrium state, namely the shift-invariant Gibbs measure $\mu_\varphi$ associated with the potential.
Hence by \cite[Theorem~1.22]{Bowen1975},
\begin{equation}\label{eq:vp-maximizer}
P(\varphi)-\int\varphi\,d\mu_{\varphi}=h_{\mu_\varphi}(\sigma).
\end{equation}

\paragraph{Ergodic decomposition.}
Let $\mathcal E_\sigma(\Sigma)$ denote the set of shift-invariant ergodic measures on $\Sigma$. We equip \(\mathcal E_\sigma(\Sigma)\) with the Borel \(\sigma\)-algebra inherited from the weak topology on probability measures.

If $\mu$ is a shift-invariant probability measure on $\Sigma$, then there exists a unique probability measure $\tau_\mu$ on $\mathcal E_\sigma(\Sigma)$ such that
\[\mu=\int_{\mathcal E_\sigma(\Sigma)}\eta\ d\tau_\mu(\eta).\]
$\tau_\mu$ is called the ergodic decomposition of $\mu$. As a consequence, for every non-negative measurable function $f$ on $\Sigma$,
\begin{equation}\label{eq:ergodic-decomp}
\int_\Sigma f(\omega)\ d\mu(\omega)=\int_{\mathcal E_\sigma(\Sigma)}\left[\int_\Sigma f(\omega)\ d\eta(\omega)\right]\ d\tau_\mu(\eta).
\end{equation}

\section{Lower semicontinuity for ergodic measures}\label{sec:ergodic}

We first consider the case of a fixed shift-invariant ergodic measure on the symbolic space. Our starting point is the lower semicontinuity of projection entropy, from which the corresponding result for Hausdorff dimension follows by the Feng--Hu dimension formula and the continuity of the Lyapunov exponent.

\begin{thm}\label{thm:lsc-ergodic}
Let $\mu$ be a shift-invariant ergodic measure on $\Sigma$. Fix $0<\gamma_1<\gamma_2<1$. Let $\mathcal F,\mathcal F_i\in\Theta_{\gamma_1,\gamma_2}(I)$ and $\mathcal F_i\to\mathcal F$ in the $C^1$ norm. Then
\begin{equation}\label{eq:hausdorff-dimension-map1}
  h_{\Pi_{\cF}}(\sigma,\mu)\leq\liminf_{i\to\infty}h_{\Pi_{\cF_i}}(\sigma,\mu).
\end{equation}
In particular, 
\begin{equation}\label{eq:hausdorff-dimension-map2}
  \dimh(\Pi_{\mathcal F})_*\mu\leq\liminf_{i\to\infty}\dimh(\Pi_{\mathcal F_i})_*\mu.
\end{equation}
\end{thm}

\begin{proof}Let $\cB$ denote the Borel subsets of $\R$. Let
\[\cP^n=\{[\mathbf u]:\mathbf u\in\Sigma_n\}\]
be the partition of $\Sigma$ into length-$n$ cylinders. For $\mathcal F\in\Theta_{\gamma_1,\gamma_2}(I), n\in\N$ set
\[a_n(\cF)=H_\mu(\cP^n\mid \Pi_\cF^{-1}\cB).\]

\medskip
\textbf{1. The sequence $(a_n(\cF))$ is subadditive.}

We are going to verify the following calculation:
\[
\begin{aligned}
a_{n+m}(\cF)
&=H_\mu(\cP^{n+m}\mid \Pi_\cF^{-1}\cB)\\
&=H_\mu(\cP^n\vee\sigma^{-n}\cP^m\mid \Pi_\cF^{-1}\cB)\\
&=H_\mu(\cP^n\mid \Pi_\cF^{-1}\cB) + H_\mu(\sigma^{-n}\cP^m\mid \widehat{\cP^n}\vee\Pi_\cF^{-1}\cB)\\
&=H_\mu(\cP^n\mid \Pi_\cF^{-1}\cB) + H_\mu(\sigma^{-n}\cP^m\mid \widehat{\cP^n}\vee\sigma^{-n}\Pi_\cF^{-1}\cB)\\
&\leq a_n(\cF) + H_\mu(\sigma^{-n}\cP^m\mid \sigma^{-n}\Pi_\cF^{-1}\cB)\\
&=a_n(\cF) + H_\mu(\cP^m\mid \Pi_\cF^{-1}\cB)\\
&=a_n(\cF)+a_m(\cF).
\end{aligned}
\]
Clearly $\cP^{n+m}=\cP^n\vee\sigma^{-n}\cP^m$ holds. 

The next step 
\[H_\mu(\cP^n\vee\sigma^{-n}\cP^m\mid \Pi_\cF^{-1}\cB)\\
=H_\mu(\cP^n\mid \Pi_\cF^{-1}\cB) + H_\mu(\sigma^{-n}\cP^m\mid \widehat{\cP^n}\vee\Pi_\cF^{-1}\cB)\]
follows from \cite[Lemma~4.4(iii)]{FengHu09} with
\[\xi=\cP^n,\quad \eta=\sigma^{-n}\cP^m,\quad\mathcal A=\Pi_\cF^{-1}\cB.\]

\cite[Lemma~4.7]{FengHu09} gives that
\[\widehat{\cP^n}\vee\Pi_\cF^{-1}\cB=\widehat{\cP^n}\vee\sigma^{-1}\Pi_\cF^{-1}\cB.\]
Iterating we get that
\[\widehat{\cP^n}\vee\Pi_\cF^{-1}\cB=\widehat{\cP^n}\vee\sigma^{-n}\Pi_\cF^{-1}\cB.\]

Removing some conditioning increases entropy, i.e. 
\[\sigma^{-n}\Pi_\cF^{-1}\cB\subseteq \widehat{\cP^n}\vee\sigma^{-n}\Pi_\cF^{-1}\cB\]
gives
\[H_\mu(\sigma^{-n}\cP^m\mid \widehat{\cP^n}\vee\sigma^{-n}\Pi_\cF^{-1}\cB)
\leq H_\mu(\sigma^{-n}\cP^m\mid \sigma^{-n}\Pi_\cF^{-1}\cB).\]

And lastly
\[H_\mu(\sigma^{-n}\cP^m\mid \sigma^{-n}\Pi_\cF^{-1}\cB) = H_\mu(\cP^m\mid \Pi_\cF^{-1}\cB)\]
holds because $\mu$ is $\sigma$-invariant. (This also follows from \cite[Lemma~4.4(i)]{FengHu09}.)

\medskip
\textbf{2. Consequence of subadditivity}

Fekete's lemma \cite[Theorem~4.10]{Walters82} gives that
\begin{equation}\label{eq:subadd}
  \lim_{n\to\infty}\frac{a_n(\cF)}{n}=\inf_{n}\frac{a_n(\cF)}{n}.
\end{equation}

\medskip
\textbf{3. Supremum formula for projection entropy}

For ergodic $\mu$, \cite[Proposition~4.10]{FengHu09} gives that
\[\lim_{n\to\infty}\frac{1}{n}\mathbf{I}_\mu(\cP^n\mid \Pi_\cF^{-1}\cB)(x)=h_\mu(\sigma)-h_{\Pi_{\cF}}(\sigma,\mu)\]
$\mu$-almost everywhere and in $L^1$. Integrating both sides we get that
\begin{equation}\label{eq:71}
\lim_{n\to\infty}\frac{1}{n}H_\mu(\cP^n\mid \Pi_\cF^{-1}\cB)=\lim_{n\to\infty}\frac{a_n(\cF)}{n}=h_\mu(\sigma)-h_{\Pi_{\cF}}(\sigma,\mu).
\end{equation}
In fact, \eqref{eq:71} holds for every shift-invariant measure $\mu$, as follows by integrating the general $L^1$ convergence statement in \cite[Proposition~4.10]{FengHu09}.
\par Rearranging and using \eqref{eq:subadd}
\begin{equation}\label{eq:projent}
h_{\Pi_{\cF}}(\sigma,\mu)=h_\mu(\sigma)-\inf_{n}\frac{a_n(\cF)}{n}=\sup_{n}\left(h_\mu(\sigma)-\frac{a_n(\cF)}{n}\right).
\end{equation}

\medskip
\textbf{4. $\boldsymbol{a_n(\cF)}$ is upper semicontinuous}

Let $\cF_i\to\cF$ in $C^1$. Then $\Pi_{\cF_i}\to\Pi_{\cF}$ uniformly. Set $\nu=(\Pi_{\cF})_*\mu$.

For $k\in\N$ let $\cQ_k$ be a translation of the $k$-dyadic grid such that ${\nu(\partial_IQ)=0}$ when $Q\in\cQ_k$. As the set of all such boundary points for all $k$ is countable, we can choose a common such translation. We just keep those intervals in $\cQ_k$ which intersect $I$. As $I$ is compact, $\cQ_k$ is finite.

We show that for a fixed $k$
\[\lim_{i\to\infty}H_\mu(\cP^n\mid \Pi_{\cF_i}^{-1}\cQ_k)= H_\mu(\cP^n\mid \Pi_{\cF}^{-1}\cQ_k).\]

By the entropy rule \cite[Lemma~4.4(iii)]{FengHu09},
\[H_\mu(\xi\mid\eta)=H_\mu(\xi\vee\eta)-H_\mu(\eta)\]
for finite measurable partitions $\xi,\eta$. Hence
\[H_\mu(\cP^n\mid \Pi_{\cF_i}^{-1}\cQ_k)=H_\mu(\cP^n\vee \Pi_{\cF_i}^{-1}\cQ_k) - H_\mu(\Pi_{\cF_i}^{-1}\cQ_k)\]
\begin{equation}\label{eq:ssp}
=\sum_{Q\in\cQ_k}\sum_{\mathbf u\in\Sigma_n} \varphi(\mu([\mathbf u]\cap \Pi_{\cF_i}^{-1}Q)) - \sum_{Q\in\cQ_k}\varphi(\mu(\Pi_{\cF_i}^{-1}Q))
\end{equation}
where $\varphi(x)=-x\log x$ and $\varphi(0)=0$.

If $\mathbf u\in\Sigma_n$ and $Q\in\cQ_k$
\begin{equation}\label{eq:muint}
\mu([\mathbf u]\cap \Pi_{\cF_i}^{-1}Q)=\int_\Sigma\mathbbm{1}_{[\mathbf u]}(\omega)\mathbbm{1}_{Q}(\Pi_{\cF_i}(\omega)) d\mu(\omega).
\end{equation}
If for $\omega\in\Sigma$, 
\[\Pi_\cF(\omega)\notin\partial_IQ,\]
then $\omega$ belongs to a set of full measure because
\[\mu(\Pi_\cF^{-1}(\partial_IQ))=\nu(\partial_IQ)=0.\]
If $\Pi_\cF(\omega)$ is not on the boundary, then there is a neighborhood which is a subset of either $\mathrm{int} Q$ or $\mathrm{ext} Q$. As
\[\Pi_{\cF_i}(\omega)\to\Pi_{\cF}(\omega)\]
the points $\Pi_{\cF_i}(\omega)$ eventually will belong to that neighborhood. Hence
\[\mathbbm{1}_{Q}(\Pi_{\cF_i}(\omega))\to\mathbbm{1}_{Q}(\Pi_{\cF}(\omega))\quad\text{for }\mu\text{-almost every }\omega.\]
As both functions are bounded by $1$ in \eqref{eq:muint}, we get that
\[\lim_i\mu([\mathbf u]\cap \Pi_{\cF_i}^{-1}Q)=\mu([\mathbf u]\cap \Pi_{\cF}^{-1}Q).\]
Similarly we can get that
\[\lim_i\mu(\Pi_{\cF_i}^{-1}Q)=\mu(\Pi_{\cF}^{-1}Q).\]
Then applying these in \eqref{eq:ssp}, we can take the limit because $\varphi$ is continuous and there are finitely many terms in the sum. Therefore we get that
\[\lim_i\left(\sum_{Q\in\cQ_k}\sum_{\mathbf u\in\Sigma_n} \varphi(\mu([\mathbf u]\cap \Pi_{\cF_i}^{-1}Q)) - \sum_{Q\in\cQ_k}\varphi(\mu(\Pi_{\cF_i}^{-1}Q))\right)\]
\[=\sum_{Q\in\cQ_k}\sum_{\mathbf u\in\Sigma_n} \varphi(\mu([\mathbf u]\cap \Pi_{\cF}^{-1}Q)) - \sum_{Q\in\cQ_k}\varphi(\mu(\Pi_{\cF}^{-1}Q)).\]
In other words
\[\lim_iH_\mu(\cP^n\mid \Pi_{\cF_i}^{-1}\cQ_k)=H_\mu(\cP^n\mid \Pi_{\cF}^{-1}\cQ_k).\]
As $\Pi_{\cF_i}^{-1}\cQ_k\subseteq\Pi_{\cF_i}^{-1}\cB$,
\begin{equation}\label{eq:afH}
a_n(\cF_i)\leq H_\mu(\cP^n\mid \Pi_{\cF_i}^{-1}\cQ_k),
\end{equation}
holds which gives that for all $k$
\[\limsup_ia_n(\cF_i)\leq H_\mu(\cP^n\mid \Pi_{\cF}^{-1}\cQ_k).\]
Using
\[\sigma(\Pi_{\cF}^{-1}\cQ_k)\subseteq \sigma(\Pi_{\cF}^{-1}\cQ_{k+1}),\qquad\sigma\left(\bigcup_k\Pi_{\cF}^{-1}\cQ_k\right)=\Pi_{\cF}^{-1}\cB,\]
\cite[Lemma~4.4(iv)]{FengHu09} gives that
\[\lim_k H_\mu(\cP^n\mid \Pi_{\cF}^{-1}\cQ_k)=H_\mu(\cP^n\mid \Pi_\cF^{-1}\cB).\]
Hence
\[\limsup_ia_n(\cF_i)\leq H_\mu(\cP^n\mid \Pi_\cF^{-1}\cB)=a_n(\cF).\]
holds.

\medskip
\textbf{5. $\boldsymbol{\mathcal F\mapsto h_{\Pi_{\cF}}(\sigma,\mu)}$ is lower semicontinuous.}

As the supremum of lower semicontinuous functions is lower semicontinuous, \eqref{eq:projent} and the upper semicontinuity of $(a_n(\cF))$ give the claim.

\medskip
\textbf{6. Equation \eqref{eq:hausdorff-dimension-map1} implies equation \eqref{eq:hausdorff-dimension-map2}.}
 
Actually we show that they are equivalent.

If $\mu$ is ergodic, then Feng-Hu's \cite[Theorem~2.8]{FengHu09} gives that $(\Pi_{\mathcal F})_*\mu$ is exact-dimensional with almost everywhere local dimension $h_{\Pi_{\cF}}(\sigma,\mu)/\chi_\mu(\cF)$. By \cite{Young82}, the Hausdorff-dimension of an exact-dimensional measure equals to its almost everywhere local dimension, hence we get
\begin{equation}\label{eq:FHm}
\dimh((\Pi_{\mathcal F})_*\mu)=\frac{h_{\Pi_{\cF}}(\sigma,\mu)}{\chi_\mu(\cF)},
\end{equation}
where 
\[\chi_\mu(\mathcal F)
 =-\int_\Sigma
 \log\left|f_{\omega_1}'\bigl(\Pi_{\mathcal F}(\sigma\omega)\bigr)\right|
 \,d\mu(\omega).\]
We show that
\begin{equation}\label{eq:Lyc}
\mathcal F\longmapsto \chi_\mu(\cF)\quad\text{is continuous}
\end{equation}
in the $C^1$ topology.

Let $\cF_j=(f_{j,1},\dots,f_{j,m}), \cF=(f_1,\dots,f_m)$ and $\cF_j\to\cF$ in the $C^1$ topology i.e.
\[||f_{j,i}-f_i||_\infty+||f'_{j,i}-f'_i||_\infty\to 0\quad\text{for all }i.\]
This yields that 
\[||\Pi_{\cF_j}-\Pi_{\cF}||_\infty\to 0.\]
Therefore
\[f'_{j,\omega_1}\bigl(\Pi_{\cF_j}(\sigma\omega)\bigr)\longrightarrow f'_{\omega_1}\bigl(\Pi_{\cF}(\sigma\omega)\bigr)\quad\text{uniformly on }\Sigma.\]
As $\mathcal F_j,\mathcal F\in\Theta_{\gamma_1,\gamma_2}(I)$, we have $0<\gamma_1\leq|f'_{j,\omega_1}|, |f'_{\omega_1}|\leq\gamma_2$ which gives that
\[\log\left|f'_{j,\omega_1}\bigl(\Pi_{\cF_j}(\sigma\omega)\bigr)\right|\longrightarrow \log\left|f'_{\omega_1}\bigl(\Pi_{\cF}(\sigma\omega)\bigr)\right|\quad\text{uniformly on }\Sigma,\]
which implies \eqref{eq:Lyc}.

Now \eqref{eq:FHm} and \eqref{eq:Lyc} give that
\[\mathcal F\longmapsto h_{\Pi_{\cF}}(\sigma,\mu)\]
is lower semicontinuous if and only if
\[\mathcal F\longmapsto \dimh((\Pi_{\mathcal F})_*\mu)\]
is lower semicontinuous.
\end{proof}

\begin{rem}
Although the defining maps of the systems in $\Theta_{\gamma_1,\gamma_2}(I)$ are of class $C^{1+\theta}$, the proof of Theorem~\ref{thm:lsc-ergodic} requires only $C^1$ convergence of the defining systems. In particular, no uniform bound on the H\"older constants of their derivatives is required.
\end{rem}

For quasi-Bernoulli measures, lower semicontinuity of the projected Hausdorff dimension holds in the $C^{1+\theta}$ topology without requiring shift-invariance of the symbolic measure \cite[Theorem~2.4]{LosoncziQB}. It is therefore natural to ask whether the assumption of shift-invariance can also be omitted from Theorem~\ref{thm:lsc-ergodic}. The following example shows that the answer is negative, even for homogeneous self-similar systems. We first establish a lemma.

\begin{lem}\label{lem:6}Let $(\eta_n)$ be a sequence of Borel probability measures on a metric space and $(p_n)$ be a finite or infinite probability vector with $p_n>0$. Set
\[\eta=\sum_{n}p_n\eta_n.\]
Then
\[\dimh\eta=\sup_n\dimh\eta_n.\]
\end{lem}
\begin{proof}If $\eta(E)=1$, then $\eta_n(E)=1$ for every $n$. Hence 
\[\dimh\eta=\inf\{\dimh E:\eta(E)=1\}\geq\inf\{\dimh E:\eta_n(E)=1\}=\dimh\eta_n,\]
which gives that
\[\dimh\eta\geq\sup_n\dimh\eta_n.\]
If for any $n$, $\dimh\eta_n=\infty$, then the claim follows immediately. Otherwise, take $\varepsilon>0$, and choose Borel sets $E_n$ such that
\[\eta_n(E_n)=1\text{ and }\dimh E_n<\dimh\eta_n+\varepsilon\qquad(n\in\N).\]
Let $E=\bigcup_nE_n$. Then $\eta_n(E)=1$ hence $\eta(E)=1$. Using the countable stability of Hausdorff-dimension we obtain
\[\dimh\eta\leq\dimh E=\sup_n\dimh E_n\leq\sup_n\dimh\eta_n+\varepsilon.\]
Letting $\varepsilon\to 0$ gives the claim.
\end{proof}

\begin{ex}\label{ex:noninvariant}
We construct an ergodic probability measure $\mu$
on $\Sigma$ which is not shift-invariant and for
which the map
\[
\cF\longmapsto\dimh(\Pi_\cF)_*\mu
\]
fails to be lower semicontinuous, even when restricted
to homogeneous self-similar systems with a common
contraction ratio.

\textbf{Step 1.} For every $0<t<1/2$, we define an IFS $\cF_t$ consisting of 9 similarities on $[-1,2]$
\[\cF_t=\left\{f_{a,b,t}(x)=\frac{x+a+tb}{3}:a,b\in\{0,1,2\}\right\}.\]
The associated symbolic space is
\[\Sigma=\bigl(\{0,1,2\}\times\{0,1,2\}\bigr)^\N.\]
We write $\Pi_t=\Pi_{\cF_t}$. If $\omega\in\Sigma,\ \omega=\bigl((a_n,b_n)\bigr)$, then it can be readily seen that
\[\Pi_t(\omega)=X+tY, \text{ where }X=\sum_{n=1}^\infty\frac{a_n}{3^n},\quad Y=\sum_{n=1}^\infty\frac{b_n}{3^n}.\]

\textbf{Step 2.} Now we define a product measure $\rho$ on $\Sigma$. Roughly, at stage $k$, choose $k$ digit pairs freely, then write $k$ zero pairs. Then concatenate the stages. Hence the pattern starts like this:
\[
\star\,0\ \mid\ \star\,\star\,0\,0\ \mid\
\star\,\star\,\star\,0\,0\,0\ \mid\ \cdots,
\]
where $0$ denotes the $(0,0)$ pair, and $\star$ denotes an arbitrary digit pair. Then add uniform mass on the free pairs. More precisely, if $\tbu\in\Sigma_n$, then $\rho([\tbu])=0$ when $\tbu$ has a pair other than $(0,0)$ at a forced position. Otherwise
\[\rho([\tbu])=9^{-\#\{\text{free positions till }|\tbu|\}}.\]
Later, we will adjust $\rho$ in order to get ergodicity.

\textbf{Step 3.} Now, we show that if $t=p/q$ is rational, then
\[\dimh(\Pi_t)_*\rho\leq\frac{1}{2}.\]
Consider the free $k$ positions at stage $k$. Suppose that the previous $s$ positions have already been written. Then this block uses positions $s+1,\dots,s+k$. The contribution of this block to $X+tY$ is
\[\sum_{j=1}^k\frac{a_{s+j}+tb_{s+j}}{3^{s+j}},\]
where $((a_{s+j},b_{s+j}))_j$ are the possible choices. If we take the common denominator, then we can write this as
\[\frac{A+tB}{3^{s+k}}=\frac{qA+pB}{q3^{s+k}}\]
using
\[A=a_{s+1}3^{k-1}+\dots+a_{s+k},\qquad B=b_{s+1}3^{k-1}+\dots+b_{s+k}.\]
Clearly $A,B\in\{0,\dots,3^k-1\}$. As $3^{s+k}$ is fixed, two different pairs $(A,B)$ give the same contribution if and only if they give the same integer $qA+pB$. Clearly
\[0\leq qA+pB < (p+q)3^k.\]
Set $S_m=1+\dots+m$. After $m$ stages, the projected prefixes take at most ${(p+q)^m3^{S_m}}$ values, and the remaining tail contributes at most $(1+t)3^{-2S_m}$. Hence after $m$ stages, we can cover the projected set by ${(p+q)^m3^{S_m}}$ intervals with length $(1+t)3^{-2S_m}$. Now fix $s>1/2$. Then by $S_m=m(m+1)/2$ we obtain
\[(p+q)^m3^{S_m}\bigl((1+t)3^{-2S_m}\bigr)^s=(1+t)^s3^{m\log_3(p+q)-(2s-1)S_m}\longrightarrow 0,\]
showing that
\[\dimh(\Pi_t)_*\rho\leq\dimh\Pi_t(K)\leq\frac{1}{2},\]
where $K$ is the support of $\rho$, i.e. all sequences satisfying the prescribed zero condition.

\textbf{Step 4.} Now we show that $\dimh(\Pi_t)_*\rho=1$ holds for almost every $t$. Clearly among the first $n$ positions at least $n/2$ are free, which yields that each ternary interval $J$ of length $3^{-n}$ we have $\rho(X\in J)\leq C3^{-\frac{n}{2}}$.
If $J$ is an arbitrary interval, then choose $n$ such that
\[3^{-(n+1)}<|J|\leq3^{-n}.\]
But then $J$ can be covered by at most $2$ ternary intervals of length $3^{-n}$, hence we get
\[\rho(X\in J)\leq C|J|^{\frac{1}{2}}.\]
The same estimate holds for $Y$.
\par As $X$ and $Y$ are independent, we obtain
\[(\Pi_t)_*\rho(J)=\rho(X+tY\in J)=\int\rho(X\in J-ty)\ d(Y_*\rho)(y) \leq C|J|^{\frac{1}{2}}.\]
Hence the mass distribution principle gives that
\[\dimh(\Pi_t)_*\rho\geq\frac{1}{2},\]
and it is exactly $1/2$ for rational $t$.
\par Set $\Phi=(X,Y):\Sigma\to\R^2$. Then for $(z_1,z_2)=z\in\R^2,\ r>0$
\[\Phi_*\rho(B(z,r))\leq\rho\bigl(X\in(z_1-r,z_1+r),Y\in(z_2-r,z_2+r)\bigr)\leq C(2r)^{1/2}C(2r)^{1/2}=C'r.\]
Again the mass distribution principle gives that
\[\dimlh\Phi_*\rho\geq 1.\]
Set
\[P_t:\R^2\to\R,\qquad P_t(x,y)=x+ty.\]
Writing $t=\tan\theta$, we have
\[P_t(x,y)=\frac{1}{\cos\theta}(x\cos\theta+y\sin\theta).\]
Up to multiplication, these are orthogonal projection to nonvertical lines. 
Since the change of parameter $t=\tan\theta$ is bi-Lipschitz on the parameter range, Marstrand's projection theorem for measures (\cite[Theorem~3.1]{HochmanShmerkin2015}) yields that for Lebesgue almost every $t$
\[\dimlh(\Pi_t)_*\rho=\dimlh(P_t)_*(\Phi_*\rho)=\min\{1,\dimlh\Phi_*\rho\}=1.\]
Therefore
\[1\geq\dimh(\Pi_t)_*\rho\geq\dimlh(\Pi_t)_*\rho=1.\]

\textbf{Step 5.} Now we define the ergodic, non shift-invariant measure on $\Sigma$. For every Borel set $A\subset\Sigma$ let
\begin{equation}\label{eq:52}
\mu(A)=\sum_{r=0}^\infty\frac{1}{2^{r+1}}\rho(\sigma^{-r}A)=\sum_{r=0}^\infty\frac{1}{2^{r+1}}(\sigma^r)_*\rho(A).
\end{equation}
Clearly $2\mu=\rho+\sigma_*\mu$. In particular, $\sigma_*\mu\leq 2\mu$, so $\sigma_*\mu\ll\mu$.
\par If $\mu$ were shift-invariant, then we would get that $\mu=\rho$, but $\rho$ is obviously not shift-invariant.
\par Let $A\subset\Sigma$ be a Borel set such that $\sigma^{-1}A=A$. Then $\sigma^{-n}A=A$ for every $n$, hence $A$ belongs to the tail $\sigma$-algebra. Since the coordinates are independent regarding  $\rho$, Kolmogorov's zero–one law yields then $\rho(A)\in\{0,1\}.$ But $\rho(A)=\rho(\sigma^{-n}A)$ which by \eqref{eq:52} gives that $\mu(A)\in\{0,1\}$, hence $\mu$ is ergodic.

\textbf{Step 6.} Now we prove that
\begin{equation}\label{eq:53}
\dimh(\Pi_t)_*\mu=\dimh(\Pi_t)_*\rho.
\end{equation}
First we show that
\begin{equation}\label{eq:51}
\dimh(\Pi_t)_*(\sigma^r)_*\rho=\dimh(\Pi_t)_*\rho\qquad (r\in\N).
\end{equation}
Set $\nu_r=(\Pi_t)_*(\sigma^r)_*\rho$. We want to show that $\dimh\nu_r=\dimh\nu_0$. As $\rho$ is a product measure, for $\tbu\in\Sigma_r$ and Borel set $B\subset\Sigma$ we have
\[\rho([\tbu]\cap\sigma^{-r}B)=\rho([\tbu])\rho(\sigma^{-r}B).\]
Hence for every Borel set $A\subset\R$
\begin{equation}\label{eq:55}
\begin{aligned}
\nu_0(A)&=\sum_{|\tbu|=r}\rho([\tbu]\cap\Pi_t^{-1}A)\\
&=\sum_{|\tbu|=r}\rho([\tbu]\cap\sigma^{-r}\Pi_t^{-1}f_{\tbu,t}^{-1}A)\\
&=\sum_{|\tbu|=r}\rho([\tbu])\rho(\sigma^{-r}\Pi_t^{-1}f_{\tbu,t}^{-1}A)\\
&=\sum_{|\tbu|=r}\rho([\tbu])\nu_r(f_{\tbu,t}^{-1}A),
\end{aligned}
\end{equation}
where in the second equality we used the identity
\[\Pi_t(\omega)=f_{\tbu,t}(\Pi_t(\sigma^{r}\omega))\qquad(\omega\in[\tbu]).\]
As $f_{\tbu,t}$ is a similarity, hence bi-Lipschitz, we get that
\[\dimh(f_{\tbu,t})_*\nu_r=\dimh\nu_r,\]
which by \eqref{eq:55} implies \eqref{eq:51}.
\par Push-forwarding \eqref{eq:52} we get
\begin{equation}\label{eq:54}
(\Pi_t)_*\mu(A)=\sum_{r=0}^\infty\frac{1}{2^{r+1}}(\Pi_t)_*(\sigma^r)_*\rho(A).
\end{equation}
\par Now applying Lemma \ref{lem:6} and \eqref{eq:51}, we obtain
\[\dimh(\Pi_t)_*\mu=\sup_r\dimh(\Pi_t)_*(\sigma^r)_*\rho=\dimh(\Pi_t)_*\rho\]
which proves \eqref{eq:53}.

\textbf{Step 7.} Finally, take a sequence $(t_n)$ of rational numbers converging to a typical $t$, i.e. where $\dimh(\Pi_t)_*\mu=\dimh(\Pi_t)_*\rho=1$ holds. Then clearly $\cF_{t_n}\to\cF_t$ in $C^1$ and
\[\liminf_{n\to\infty}\dimh(\Pi_{t_n})_*\mu=\frac{1}{2}<1=\dimh(\Pi_t)_*\mu,\]
showing that the mapping $\cF\mapsto\dimh(\Pi_\cF)_*\mu$ is not lower semicontinuous.\qed
\end{ex}

\subsection{Joint lower semicontinuity}
We now allow both the defining system and the symbolic measure to vary. Weak convergence of shift-invariant ergodic measures alone does not guarantee lower semicontinuity of the projected Hausdorff dimension, even when the defining system is fixed. It is therefore natural to ask how large the dimension drop can be. The following theorem provides a quantitative answer in terms of the loss of symbolic entropy.

\begin{thm}\label{thm:lsc-joint}
Let $\mu,\mu_i$ be shift-invariant ergodic measures on $\Sigma$ such that $\mu_i\Rightarrow\mu$. Fix $0<\gamma_1<\gamma_2<1$. Let $\mathcal F,\mathcal F_i\in\Theta_{\gamma_1,\gamma_2}(I)$ and $\mathcal F_i\to\mathcal F$ in the $C^1$ norm. Set
\[d_i=\dimh(\Pi_{\mathcal F_i})_*\mu_i,\qquad d=\dimh(\Pi_{\mathcal F})_*\mu.\]
Then
\begin{equation}\label{eq:hausdorff-dimension-map3}
  \liminf_{i\to\infty}d_i\geq d-\frac{h_\mu(\sigma)-\liminf_{i\to\infty}h_{\mu_i}(\sigma)}{\chi_\mu(\cF)}.
\end{equation}
\end{thm}

\begin{proof}We indicate the changes to the proof of Theorem \ref{thm:lsc-ergodic} needed when the symbolic measure varies.

Define
\[a_n(\cF,\eta)=H_\eta(\cP^n\mid \Pi_\cF^{-1}\cB),\]
which is subadditive by point 1. Hence we have the formula

\begin{equation}\label{eq:uQ0}
h_\eta(\sigma)-h_{\Pi_{\cF}}(\sigma,\eta)=\inf_{n}\frac{a_n(\cF,\eta)}{n}.
\end{equation}
Modifying step 4 of the proof of Theorem \ref{thm:lsc-ergodic}, we can show that for a fixed $n$, $a_n(\cF,\eta)$ is jointly upper semicontinuous. In order to show 
\[\lim_{i\to\infty}H_{\mu_i}(\cP^n\mid \Pi_{\cF_i}^{-1}\cQ_k)= H_{\mu}(\cP^n\mid \Pi_{\cF}^{-1}\cQ_k),\]
we would need
\[\lim_i\mu_i([\mathbf u]\cap \Pi_{\cF_i}^{-1}Q)=\mu([\mathbf u]\cap \Pi_{\cF}^{-1}Q) \quad\text{and}\quad
\lim_i\mu_i(\Pi_{\cF_i}^{-1}Q)=\mu(\Pi_{\cF}^{-1}Q).\]
Set \(\Pi_i=\Pi_{\mathcal F_i}\), \(\Pi=\Pi_{\mathcal F}\), and \(C=[\mathbf u]\). Clearly
\[|\mu_i(C\cap \Pi_i^{-1}Q)-\mu(C\cap \Pi^{-1}Q)|\leq\]
\begin{equation}\label{eq:uQ}
|\mu_i(C\cap \Pi_i^{-1}Q)-\mu_i(C\cap \Pi^{-1}Q)| + |\mu_i(C\cap \Pi^{-1}Q)-\mu(C\cap \Pi^{-1}Q)|.
\end{equation}
Regarding the first term,
\[\left|\mu_i\bigl(C\cap\Pi_i^{-1}(Q)\bigr)
      -\mu_i\bigl(C\cap\Pi^{-1}(Q)\bigr)\right|
\]
\[= \left|\mu_i\bigl(C\cap(\Pi_i^{-1}(Q)-\Pi^{-1}(Q))\bigr)
      -\mu_i\bigl(C\cap(\Pi^{-1}(Q)-\Pi_i^{-1}(Q))\bigr)\right|
\]
\[
\le \mu_i\bigl(\Pi_i^{-1}(Q)-\Pi^{-1}(Q)\bigr)+\mu_i\bigl(\Pi^{-1}(Q)-\Pi_i^{-1}(Q)\bigr).
\]
Now fix $\delta>0$. As $\Pi_i\to\Pi$ uniformly, for all sufficiently large $i$, ${|\Pi_i(\omega)-\Pi(\omega)|<\delta}$. If exactly one of $\Pi_i(\omega)$ and $\Pi(\omega)$ belongs to $Q$, then ${\mathrm{dist}(\Pi(\omega),\partial Q)\leq\delta}$.
Set $F_\delta=\{\omega:\mathrm{dist}(\Pi(\omega),\partial Q)\leq\delta\}.$ Therefore we get
\[\left|\mu_i\bigl(C\cap\Pi_i^{-1}(Q)\bigr)
      -\mu_i\bigl(C\cap\Pi^{-1}(Q)\bigr)\right|\leq\mu_i(F_\delta).\]
As $F_\delta$ is closed, by the closed-set inequality for weak convergence,
\[\limsup_i\mu_i(F_\delta)\leq\mu(F_\delta).\]
When \(\delta\downarrow0\), the set $F_\delta$ decreases to $\Pi^{-1}(\partial Q)$, thus $\mu(F_\delta)\to\mu(\Pi^{-1}(\partial Q))=0$ which gives that the first term in \eqref{eq:uQ} converges to $0$.

Regarding the second term in \eqref{eq:uQ}, as $C$ is clopen,
\[\partial(C\cap \Pi_{\cF}^{-1}Q)\subseteq C\cap \partial(\Pi_{\cF}^{-1}Q)\subseteq C\cap \Pi_{\cF}^{-1}(\partial Q)\subseteq \Pi_{\cF}^{-1}(\partial Q).\]
Then $\mu(\Pi_{\cF}^{-1}(\partial Q))=\nu(\partial Q)=0$ and $\mu_i\Rightarrow\mu$ give that the second term in \eqref{eq:uQ} also converges to $0$.

Similarly to \eqref{eq:afH},
\[a_n(\cF_i,\mu_i)\leq H_{\mu_i}(\cP^n\mid \Pi_{\cF_i}^{-1}\cQ_k),\]
holds which gives that for all $k$
\[\limsup_ia_n(\cF_i,\mu_i)\leq H_\mu(\cP^n\mid \Pi_{\cF}^{-1}\cQ_k).\]
Again
\[\lim_k H_\mu(\cP^n\mid \Pi_{\cF}^{-1}\cQ_k)=H_\mu(\cP^n\mid \Pi_\cF^{-1}\cB)\]
yields that
\[\limsup_ia_n(\cF_i,\mu_i)\leq H_\mu(\cP^n\mid \Pi_\cF^{-1}\cB)=a_n(\cF,\mu).\]

Therefore we get that
\[h_\eta(\sigma)-h_{\Pi_{\cF}}(\sigma,\eta)\]
is the infimum of upper semicontinuous functions, hence it is upper semicontinuous.

Consider
\[\liminf_ih_{\Pi_{\cF_i}}(\sigma,\mu_i)=\liminf_i \bigl(h_{\mu_i}(\sigma)-(h_{\mu_i}(\sigma)-h_{\Pi_{\cF_i}}(\sigma,\mu_i))\bigr)\]
\[\geq\liminf_i h_{\mu_i}(\sigma)-\limsup_i(h_{\mu_i}(\sigma)-h_{\Pi_{\cF_i}}(\sigma,\mu_i))\]
\[\geq\liminf_i h_{\mu_i}(\sigma)-(h_{\mu}(\sigma)-h_{\Pi_{\cF}}(\sigma,\mu))\]
\[=h_{\Pi_{\cF}}(\sigma,\mu)-(h_{\mu}(\sigma)-\liminf_i h_{\mu_i}(\sigma)).\]
Dividing by $\chi_\mu(\cF)$
\[\liminf_i\frac{h_{\Pi_{\cF_i}}(\sigma,\mu_i)}{\chi_\mu(\cF)}
\geq \frac{h_{\Pi_{\cF}}(\sigma,\mu)}{\chi_\mu(\cF)} 
- \frac{h_\mu(\sigma)-\liminf_i h_{\mu_i}(\sigma)}{\chi_\mu(\cF)}.
\]
For showing 
\[\liminf_i\frac{h_{\Pi_{\cF_i}}(\sigma,\mu_i)}{\chi_\mu(\cF)}=\liminf_i\frac{h_{\Pi_{\cF_i}}(\sigma,\mu_i)}{\chi_{\mu_i}(\cF_i)}=\liminf_i\dimh(\Pi_{\cF_i})_*\mu_i\]
we would need that $\chi_{\mu_i}(\cF_i)\to\chi_\mu(\cF)>0$. To see this,
\[|\chi_{\mu_i}(\cF_i)-\chi_\mu(\cF)|\leq|\chi_{\mu_i}(\cF_i)-\chi_{\mu_i}(\cF)|+|\chi_{\mu_i}(\cF)-\chi_\mu(\cF)|.\]
The first term converges to $0$ because the logarithmic derivative functions converge uniformly by $C^1$ convergence, and so does the second term because $\mu_i\Rightarrow\mu$.
\end{proof}

\begin{rem}\label{rem:measurability}
The proof of Theorem \ref{thm:lsc-joint} also gives that the map
\[F:\Theta_{\gamma_1,\gamma_2}(I)\times\cM_\sigma(\Sigma)\to\R,\quad F(\cF,\eta)=h_\eta(\sigma)-h_{\Pi_{\cF}}(\sigma,\eta)\]
is jointly upper semicontinuous. Indeed, the proof of the joint upper semicontinuity of $a_n(\cF,\eta)$ does not use ergodicity. The claim then follows from \eqref{eq:subadd} and \eqref{eq:71}, both of which hold for arbitrary shift-invariant measures.

Since symbolic entropy is upper semicontinuous by \cite[Theorem~8.2]{Walters82}, we obtain that the map
\[(\cF,\eta)\mapsto h_{\Pi_{\cF}}(\sigma,\eta)\]
is Borel measurable.\qed
\end{rem}

By the upper semicontinuity of symbolic entropy \cite[Theorem~8.2]{Walters82}, weak convergence $\mu_i\Rightarrow\mu$ implies that 
\[
\limsup_{i\to\infty}h_{\mu_i}(\sigma)
\leq h_\mu(\sigma).
\]
Consequently, the entropy loss
\[
h_\mu(\sigma)-\liminf_{i\to\infty}h_{\mu_i}(\sigma)
\]
is nonnegative and vanishes precisely when $h_{\mu_i}(\sigma)\to h_\mu(\sigma)$. We thus obtain the following immediate consequence of Theorem~\ref{thm:lsc-joint}.

\begin{cor}\label{cor:syment}
Let $\mu,\mu_i$ be shift-invariant ergodic measures on $\Sigma$ such that
\[\mu_i\Rightarrow\mu\qquad \text{ and }\qquad  h_{\mu_i}(\sigma)\to h_\mu(\sigma).\]
Fix $0<\gamma_1<\gamma_2<1$. Let $\mathcal F,\mathcal F_i\in\Theta_{\gamma_1,\gamma_2}(I)$ and $\mathcal F_i\to\mathcal F$ in the $C^1$ norm. 
Then
\[
  \dimh(\Pi_{\mathcal F})_*\mu\leq\liminf_{i\to\infty}\dimh(\Pi_{\mathcal F_i})_*\mu_i.\tag*{\qed}
\]
\end{cor}

For quasi-Bernoulli measures with a common quasi-Bernoulli constant, weak convergence of the symbolic measures suffices for joint lower semicontinuity when the defining systems converge in the $C^{1+\theta}$ topology \cite[Theorem~2.5]{LosoncziQB}. The following example shows that weak convergence alone is insufficient for general shift-invariant ergodic measures, even when the defining system is fixed. It also shows that the lower bound in Theorem~\ref{thm:lsc-joint} is sharp.

\begin{ex}Let $\mu$ be the Bernoulli measure on $\Sigma=\{0,1\}^{\N}$ with the probability vector $(1/2,1/2)$. Then $\mu([\mathbf u])=2^{-k}$ if $\mathbf u\in\Sigma_k$.

For each $i\in\N$, let $W_i$ be the word which we get when we concatenate all $2^i$ binary words of length $i$ in lexicographic order. E.g.
\[W_2=00011011.\]
Concatenate $W_i$ infinitely, to get
\[\omega^{(i)}=W_iW_iW_i\dots\]
Since $W_i$ has length $L_i=i2^i$, set
\[\mu_i=\frac{1}{L_i}\sum_{k=0}^{L_i-1}\delta_{\sigma^k\omega^{(i)}}.\]
In other words, we take whole shift orbit $\omega^{(i)}, \sigma\omega^{(i)}, \sigma^2\omega^{(i)},\dots,\sigma^{L_i-1}\omega^{(i)}$, and we distribute equal mass among the points.

Clearly $\mu_i$ is $\sigma$-invariant, because $\sigma$ permutes the points and they have equal mass.

Furthermore $\mu_i$ is ergodic, because if an invariant set contains one point from the orbit, then it contains all, i.e. it has either $0$ or $1$ mass.

Now we show that $\mu_i\Rightarrow\mu$. Fix $\mathbf u\in\Sigma_k$, and take $i>k$. Choose a starting position in $W_i$ uniformly. It means that we choose one of the $2^i$ blocks uniformly and then one of its $i$ positions uniformly. If the chosen position is among the first $i-k+1$ positions of a block, then the next $k$ digits lie within the block completely. Hence $2^{i-k}$ of the $2^i$ blocks have $\mathbf u$ at that position. Only the last $k-1$ positions can cross the boundary of a block. Therefore
\[\frac{i-k+1}{i}2^{-k}\leq\mu_i([\mathbf u])\leq\frac{(i-k+1)2^{i-k}+(k-1)2^i}{i2^i}=\frac{i-k+1}{i}2^{-k}+\frac{k-1}{i},\]
which gives that $\lim_i\mu_i([\mathbf u])=2^{-k}$.

Fix the following IFS on $[-1,2]$:
\[f_0(x)=\frac{x}{2},\qquad f_1(x)=\frac{x}{2}+\frac{1}{2}.\]
Evidently $\Pi_\cF(\omega)=\sum_{n=1}^\infty\omega_n2^{-n}$. As the support of $\mu_i$ consists of finitely many points, the support of $(\Pi_\cF)_*\mu_i$ is also finite, thus
\[\dimh(\Pi_\cF)_*\mu_i=0\quad (i\in\N).\]
But $(\Pi_\cF)_*\mu$ is the Lebesgue measure on $[0,1]$, because every dyadic interval of length $2^{-k}$ has mass $2^{-k}$. Therefore we get that weak convergence alone is not enough to get lower semicontinuity:
\[\liminf_i\dimh(\Pi_\cF)_*\mu_i=0<1=\dimh(\Pi_\cF)_*\mu.\]
Furthermore it can be readily seen that
\[h_{\mu_i}(\sigma)=0\,\,(i\in\N),\qquad h_{\mu}(\sigma)=\log 2,\qquad \chi_\mu(\cF)=\log 2.\]
If we plug in those values into \eqref{eq:hausdorff-dimension-map3}, we get 
\[0 = 1-\frac{\log 2-0}{\log 2}\]
showing that the inequality is sharp.
\qed
\end{ex}

As an application of Theorem~\ref{thm:lsc-joint}, we strengthen the joint lower semicontinuity result for invariant Gibbs measures established in \cite[Theorem~2.6]{LosoncziQB}. There, the defining systems are assumed to converge in the $C^{1+\theta}$ topology and the potentials in a fixed $C^\alpha$ norm. We show that $C^1$ convergence of the defining systems and uniform convergence of the potentials suffice. In particular, the potentials need not belong to a common H\"older class.
The argument relies on the variational principle for pressure and avoids the need for uniform control of the Gibbs constants.

\begin{thm}For $0<\gamma_1<\gamma_2<1$, let $\mathcal F,\mathcal F_i\in\Theta_{\gamma_1,\gamma_2}(I)$ and $\mathcal F_i\to\mathcal F$ in $C^1$. Let $\varphi_i,\varphi$ be Hölder continuous potentials on $\Sigma$ (not necessarily in the same $C^\alpha$ Hölder class) such that $\varphi_i\to\varphi$ uniformly. Let $\mu_{\varphi_i},\mu_\varphi$ denote the (uniquely determined) associated shift-invariant Gibbs measures. Then
\begin{equation}
  \dimh(\Pi_{\mathcal F})_*\mu_\varphi\leq\liminf_{i\to\infty}\dimh(\Pi_{\mathcal F_i})_*\mu_{\varphi_i}.
\end{equation}
\end{thm}
\begin{proof}Write $\mu_i=\mu_{\varphi_i},\,\mu=\mu_\varphi$.

First we prove that $\mu_i\Rightarrow\mu$. Take a weak limit of $(\mu_i)$: $\mu_{i_j}\Rightarrow\nu$. A weak accumulation point exists, because the space of probability measures on $\Sigma$ is weakly compact. Since each $\mu_{i_j}$ is $\sigma$-invariant and $\sigma$ is continuous, $\nu$ is $\sigma$-invariant as well.

By the upper semicontinuity of the symbolic entropy (\cite[Theorem~8.2]{Walters82}),
\[h_\nu(\sigma)+\int\varphi\,d\nu\geq\limsup_j\left(h_{\mu_{i_j}}(\sigma)+\int\varphi_{i_j}\,d\mu_{i_j}\right)\]
\[=\limsup_jP(\varphi_{i_j})=\lim_jP(\varphi_{i_j})=P(\varphi).\]
Where we used that each \(\mu_{i_j}\) is an equilibrium state for its own potential \(\varphi_{i_j}\) (see \eqref{eq:vp-maximizer}), and $P(\varphi_{i_j})\to P(\varphi)$ holds because
\[|P(\varphi_{i_j})-P(\varphi)|\leq||\varphi_{i_j}-\varphi||_\infty.\]
By the variational principle (see \eqref{eq:variational-principle}) we get the reverse inequality
\[h_\nu(\sigma)+\int\varphi\,d\nu\leq P(\varphi).\]
Thus $\nu=\mu$ by the uniqueness of the shift-invariant Gibbs measure $\mu$. Since every weak accumulation point equals to $\mu$, we obtain $\mu_i\Rightarrow\mu$.

Now $\varphi_i\to\varphi$ uniformly and $\mu_i\Rightarrow\mu$ implies
\[h_{\mu_i}(\sigma)=P(\varphi_i)-\int\varphi_i\,d\mu_i\longrightarrow P(\varphi)-\int\varphi\,d\mu=h_\mu(\sigma).\]
Then by Theorem \ref{thm:lsc-joint} we get the claim.
\end{proof}

\section{Continuity for a fixed iterated function system}\label{sec:continuity}
In this section, we fix the iterated function system $\cF$ and investigate the dependence of the projected Hausdorff dimension on the symbolic measure. By Corollary~\ref{cor:syment}, lower semicontinuity holds under weak convergence of shift-invariant ergodic measures accompanied by convergence of their symbolic entropies. We now investigate conditions under which continuity holds.

We first consider systems satisfying the asymptotically weak separation condition (AWSC) introduced in \cite[Definition~2.14]{FengHu09}.
For $n\in\N$, set
\[
t_n(\mathcal F)
=\sup_{x\in\mathbb R}
  \#\{f_{\mathbf u}:\mathbf u\in\Sigma_n,\,
                    x\in f_{\mathbf u}(\Lambda_{\mathcal F})\}.
\]
Each distinct map is counted once. We say that $\mathcal F$ satisfies
the asymptotically weak separation condition (AWSC) if
\[
\lim_{n\to\infty}\frac{\log t_n(\mathcal F)}{n}=0.
\]
We show that for a fixed IFS satisfying AWSC, the previous lower semicontinuity results upgrade to continuity.

\begin{prp}For $0<\gamma_1<\gamma_2<1$ let $\cF\in\Theta_{\gamma_1,\gamma_2}(I)$ satisfying the asymptotically weak separation condition. Let $\mu,\mu_i$ be shift-invariant ergodic measures on $\Sigma$ such that
\[\mu_i\Rightarrow\mu\qquad \text{ and }\qquad  h_{\mu_i}(\sigma)\longrightarrow h_\mu(\sigma).\]
Then
\[  \dimh(\Pi_{\mathcal F})_*\mu_i\longrightarrow \dimh(\Pi_{\mathcal F})_*\mu.\]
\end{prp}
\begin{proof}If $\cF$ satisfies AWSC, then \cite[Proposition~4.20]{FengHu09} gives that the map
\[\mu\longmapsto h_{\Pi_\cF}(\sigma,\mu)\]
is upper semicontinuous on the space of $\sigma$-invariant measures equipped with the topology of weak convergence. Since $\mu\mapsto\chi_{\mu}(\cF)>0$ is continuous, 
\[\mu\longmapsto \frac{h_{\Pi_\cF}(\sigma,\mu)}{\chi_{\mu}(\cF)}\]
is also upper semicontinuous on the space of shift-invariant probability measures.
By the Feng-Hu dimension formula, its restriction to space of ergodic measures is
\[\mu\longmapsto \dimh(\Pi_{\mathcal F})_*\mu.\]
Now together with Corollary \ref{cor:syment} this gives the claim.
\end{proof}

We next consider fixed self-similar systems on the real line. Without imposing any separation condition, we prove upper semicontinuity of the projected Hausdorff dimension at every Bernoulli measure within the class of shift-invariant ergodic measures. Combined with Corollary~\ref{cor:syment}, this yields continuity whenever the symbolic entropies also converge. The proof uses the dimension formula of Kittle and Kogler \cite[Theorem~1.1]{KittleKogler2026} in terms of random walk entropy.

\begin{thm}Let $\cF=(f_1,\dots,f_m)$ be a fixed self-similar IFS on $\R$. If $\mu_i$ are shift-invariant and ergodic measures on $\Sigma$ such that $\mu_i\Rightarrow\mu$ and $\mu$ is Bernoulli, then
\begin{equation}\label{eq:11}
\limsup_i\dimh(\Pi_\cF)_*\mu_i\leq\dimh(\Pi_\cF)_*\mu.
\end{equation}
If in addition, $h_{\mu_i}(\sigma)\to h_\mu(\sigma)$ holds, then
\begin{equation}\label{eq:12}
\lim_i\dimh(\Pi_\cF)_*\mu_i=\dimh(\Pi_\cF)_*\mu.
\end{equation}
\end{thm}
\begin{proof}Corollary \ref{cor:syment} and \eqref{eq:11} give \eqref{eq:12}. Hence we just show \eqref{eq:11}.

For $\omega\in\Sigma, n\in\N$ set
\[G_n(\omega)=f_{\omega_1}\circ\cdots\circ f_{\omega_n}.\]
The Shannon entropy of $G_n$ is defined by
\[H_\eta(G_n)=-\sum_g\eta(G_n=g)\log\eta(G_n=g).\]
We show that for $\sigma$-invariant $\eta$, the sequence $(H_\eta(G_n))$ is subadditive. Clearly
\[G_{n+k}(\omega)=G_n(\omega)\circ G_k(\sigma^n\omega).\]
Thus
\[H_\eta(G_{n+k})\leq H_\eta(G_n,G_k\circ\sigma^n)\leq H_\eta(G_n)+H_\eta(G_k\circ\sigma^n)=H_\eta(G_n)+H_\eta(G_k),\]
where in the last step we used $\sigma$-invariance. 

Then Fekete's lemma \cite[Theorem~4.10]{Walters82} gives that
\begin{equation}\label{eq:21}
r_\cF(\eta):=\lim_n\frac{H_\eta(G_n)}{n}=\inf_n\frac{H_\eta(G_n)}{n}.
\end{equation}
Obviously
\[\eta(G_n=g)=\sum_{\substack{\mathbf u\in\Sigma_n \\ f_{\mathbf u}=g}}\eta([\mathbf u]).\]
As the cylinder sets are clopen, if $\mu_i\Rightarrow\mu$, then $\mu_i(G_n=g)\to\mu(G_n=g)$ for every $g$, so we obtain
\[\lim_i H_{\mu_i}(G_n)= H_{\mu}(G_n).\]
By \eqref{eq:21}, $r_\cF(\eta)$ is an infimum of continuous functions, therefore upper semicontinuous in the weak topology.

Next we show that
\begin{equation}\label{eq:22}
h_{\Pi_\cF}(\sigma,\eta)\leq r_\cF(\eta).
\end{equation}
Set $\Pi=\Pi_\cF$. \cite[Lemma~4.8]{FengHu09} gives that
\[nh_{\Pi}(\sigma,\eta)=H_\eta(\cP^n\mid \sigma^{-n}\Pi^{-1}\cB)-H_\eta(\cP^n\mid \Pi^{-1}\cB).\]
It follows from \cite[Lemma~4.4(iii)]{FengHu09} that
\[
\begin{aligned}
H_\eta(\mathcal P^n\mid \sigma^{-n}\Pi^{-1}\mathcal B)&=H_\eta(G_n\mid \sigma^{-n}\Pi^{-1}\mathcal B)+H_\eta(\mathcal P^n\mid \widehat G_n\vee\sigma^{-n}\Pi^{-1}\mathcal B),\\
H_\eta(\mathcal P^n\mid \Pi^{-1}\mathcal B)&=H_\eta(G_n\mid \Pi^{-1}\mathcal B)+H_\eta(\mathcal P^n\mid \widehat G_n\vee\Pi^{-1}\mathcal B).
\end{aligned}
\]
Since $\Pi(\omega)=G_n(\omega)\bigl(\Pi(\sigma^n\omega)\bigr)$ and each value of $G_n$ is invertible, the pairs $(G_n,\Pi\circ\sigma^n)$ and $(G_n,\Pi)$ determine each other measurably. Therefore
\[\widehat G_n\vee\sigma^{-n}\Pi^{-1}\mathcal B=\widehat G_n\vee\Pi^{-1}\mathcal B.\]
Subtracting gives that
\[nh_{\Pi}(\sigma,\eta)=H_\eta(G_n\mid \sigma^{-n}\Pi^{-1}\mathcal B) - H_\eta(G_n\mid \Pi^{-1}\mathcal B)\leq H_\eta(G_n\mid \sigma^{-n}\Pi^{-1}\mathcal B)\leq H_\eta(G_n).\]
Dividing by $n$ and taking the limit, we get \eqref{eq:22}.

If $\eta$ is ergodic, then \cite[Theorem~2.8]{FengHu09} and \eqref{eq:22} give that
\begin{equation}\label{eq:23}
\dimh(\Pi_\cF)_*\eta=\min\left\{1,\frac{h_{\Pi}(\sigma,\eta)}{\chi_\eta(\cF)}\right\}\leq\min\left\{1,\frac{r_\cF(\eta)}{\chi_\eta(\cF)}\right\}.
\end{equation}

Now if $\mu$ is a Bernoulli measure on $\Sigma$, then $\mu=p^\N$, where $p$ is a probability vector. Define a measure on the similarities:
\[\lambda=\sum_{i=1}^mp_i\delta_{f_i}.\]
Let us take the $n$-fold convolution of $\lambda$ with itself with respect to the composition of functions:
\[\lambda^{*n}=\sum_{\tbu\in\Sigma_n}p_\tbu\delta_{f_\tbu}.\]
As $\mu$ is Bernoulli, if $\tbu\in\Sigma_n$, then 
\[\mu(G_n=g)=\sum_{\substack{\mathbf u\in\Sigma_n \\ f_{\mathbf u}=g}}\mu([\mathbf u])=\sum_{\substack{\mathbf u\in\Sigma_n \\ f_{\mathbf u}=g}}p_{\mathbf u}=\lambda^{*n}(g).\]
It yields that $H_\mu(G_n)=H(\lambda^{*n})$ and
\[r_\cF(\mu)=\lim_n\frac{H_\mu(G_n)}{n}=\lim_n\frac{H(\lambda^{*n})}{n}=h_{\mathrm{RW}}(\lambda),\]
where the last term is the random walk entropy of $\lambda$. By \cite[Theorem~1.1]{KittleKogler2026}
\begin{equation}\label{eq:24}
\dimh(\Pi_\cF)_*\mu=\min\left\{1,\frac{h_{\mathrm{RW}}(\lambda)}{\chi_\mu(\cF)}\right\}=\min\left\{1,\frac{r_\cF(\mu)}{\chi_\mu(\cF)}\right\}.
\end{equation}
Clearly if $\mu_i\Rightarrow\mu$, then $\chi_{\mu_i}(\cF)\to\chi_{\mu}(\cF)$. Then by \eqref{eq:23}, the upper semicontinuity of $r_\cF$ and \eqref{eq:24}, we get that
\[\limsup_i\dimh(\Pi_\cF)_*\mu_i\leq\limsup_i\min\left\{1,\frac{r_\cF(\mu_i)}{\chi_{\mu_i}(\cF)}\right\}\]
\[\leq \min\left\{1,\frac{r_\cF(\mu)}{\chi_{\mu}(\cF)}\right\}=\dimh(\Pi_\cF)_*\mu.\qedhere\]
\end{proof}

\section{Extension to arbitrary shift-invariant measures}\label{sec:invariant}

We now return to the setting of a fixed symbolic measure and show that the ergodicity assumption in Theorem~\ref{thm:lsc-ergodic} can be removed. Our approach is based on the ergodic decomposition of shift-invariant measures.

For a nonergodic symbolic measure, the projected measure need not be exact-dimensional, and its Hausdorff and entropy dimensions need not coincide. We therefore investigate these two notions of dimension separately. We begin by expressing the Hausdorff dimension of the projected measure in terms of the dimensions of its projected ergodic components.

\begin{lem}\label{lem:1}Let $\mu$ be a shift-invariant probability measure on $\Sigma$ and let $\tau_\mu$ be its ergodic decomposition. If $\mathcal F\in\Theta_{\gamma_1,\gamma_2}(I)$, then
\[\dimh(\Pi_{\mathcal F})_*\mu=\operatorname*{ess\,sup}_{\eta\sim\tau_\mu}\dimh(\Pi_{\mathcal F})_*\eta.\]
\end{lem}
\begin{proof}Fix $\cF=(f_1,\dots,f_m)$. Throughout the proof write
\[\pi=\Pi_\cF,\qquad\nu=\pi_*\mu,\qquad\nu_\eta=\pi_*\eta,\qquad D(\eta)=\dimh\nu_\eta.\]
The map $\eta\mapsto D(\eta)$ is Borel measurable. Indeed, by \cite[Theorem~2.8]{FengHu09}
\[D(\eta)=\frac{h_\pi(\sigma,\eta)}{\chi_\eta(\cF)}.\]
The map $\eta\mapsto h_\pi(\sigma,\eta)$ is Borel measurable by Remark \ref{rem:measurability}, while the Lyapunov exponent is continuous.

Push-forwarding the ergodic decomposition, we obtain
\begin{equation}\label{eq:30}
\nu=\int_{\mathcal E_\sigma(\Sigma)}\nu_\eta\ d\tau_\mu(\eta).
\end{equation}

\textbf{Step 1. Compare the local dimension of \(\boldsymbol\nu\) with the dimension of each projected ergodic component.}
\par Set
\begin{equation}\label{eq:39}
\underline d_\nu(x)=\liminf_{r\to 0^+}\frac{\log\nu(B(x,r))}{\log r}.
\end{equation}
Fix an ergodic $\eta$. By the Besicovitch differentiation theorem for measures, the limit
\[\lim_{r\to 0^+}\frac{\nu(B(x,r))}{\nu_\eta(B(x,r))}\]
exists and is finite for $\nu_\eta$ almost every $x$. For each such $x$, there is a finite $C_x>0$ such that
\[\nu(B(x,r))\leq C_x\nu_\eta(B(x,r))\]
for all small $r$. Taking the logarithm, dividing by $\log r$ and tending to $0$ with $r$ yields
\[\underline d_\nu(x)\geq\underline d_{\nu_\eta}(x).\]
By \cite[Theorem~2.8]{FengHu09}, $\nu_\eta$ is exact dimensional, and we obtain
\begin{equation}\label{eq:31}
\underline d_\nu(\pi\omega)\geq D(\eta)\qquad\text{for }\eta\text{ almost every }\omega.
\end{equation}

\textbf{Step 2. The equality holds in \eqref{eq:31} for almost every component.}
\par Define
\[L(\omega)=-\log\left|f'_{\omega_1}\bigl(\pi(\sigma\omega)\bigr)\right|,\]
and its Birkhoff average
\[\lambda(\omega)=\lim_{k\to\infty}\frac{1}{k}\sum_{j=0}^{k-1}L(\sigma^{j}\omega).\]
For every ergodic $\eta$, Birkhoff's theorem gives that
\begin{equation}\label{eq:32}
\lambda(\omega)=\int L\ d\eta=\chi_\eta(\cF)\qquad\text{for }\eta\text{ almost every }\omega.
\end{equation}
\cite[Theorem~2.8]{FengHu09} gives that
\[\lambda(\omega)\underline d_\nu(\pi\omega)=h_\pi(\sigma,\mu,\omega)\qquad\text{for }\mu\text{ almost every }\omega,\]
where $h_\pi(\sigma,\mu,\omega)$ is the local projection entropy. By \cite[Definition~2.1]{FengHu09}, its integral is the projection entropy $h_\pi(\sigma,\mu)$. Hence
\begin{equation}\label{eq:61}
\int_\Sigma\lambda(\omega)\underline d_\nu(\pi\omega)\ d\mu(\omega)=h_\pi(\sigma,\mu).
\end{equation}
The ergodic part of \cite[Theorem~2.8]{FengHu09} gives that
\begin{equation}\label{eq:33}
\chi_\eta(\cF)D(\eta)=h_\pi(\sigma,\eta).
\end{equation}
\cite[Theorem~2.2(ii)]{FengHu09} yields that
\begin{equation}\label{eq:34}
h_\pi(\sigma,\mu)=\int_{\mathcal E_\sigma(\Sigma)} h_\pi(\sigma,\eta)\ d\tau_\mu(\eta).
\end{equation}
Applying \eqref{eq:ergodic-decomp} for $\lambda(\omega)\underline d_\nu(\pi\omega)$ and using \eqref{eq:61}, we obtain
\[h_\pi(\sigma,\mu)=\int_{\mathcal E_\sigma(\Sigma)}\left[\int_\Sigma \lambda(\omega)\underline d_\nu(\pi\omega)\ d\eta(\omega)\right]\ d\tau_\mu(\eta).\]
Now fix $\eta$ in the outer integral. By \eqref{eq:32}, $\lambda(\omega)=\chi_\eta(\cF)$ for $\eta$ almost every $\omega$. Therefore
\begin{equation}\label{eq:35}
h_\pi(\sigma,\mu)=\int_{\mathcal E_\sigma(\Sigma)}\chi_\eta(\cF)\left[\int_\Sigma \underline d_\nu(\pi\omega)\ d\eta(\omega)\right]\ d\tau_\mu(\eta).
\end{equation}
Notice that the local dimension still regards for $\nu=\pi_*\mu$. Disintegrating changes the measure of integration to $\eta$, while the function $\omega\mapsto \underline d_\nu(\pi\omega)$ remains the same.
\par Now substitute $\chi_\eta(\cF)D(\eta)=h_\pi(\sigma,\eta)$ from \eqref{eq:33} into \eqref{eq:34}, which gives
\begin{equation}\label{eq:36}
h_\pi(\sigma,\mu)=\int_{\mathcal E_\sigma(\Sigma)} \chi_\eta(\cF)D(\eta)\ d\tau_\mu(\eta).
\end{equation}
Now subtract \eqref{eq:36} from \eqref{eq:35}. Hence we get
\[0=\int_{\mathcal E_\sigma(\Sigma)}\chi_\eta(\cF)\left[\int_\Sigma \underline d_\nu(\pi\omega)\ d\eta(\omega)-D(\eta)\right]\ d\tau_\mu(\eta).\]
As $D(\eta)$ depends on $\eta$ only, 
\[D(\eta)=\int_\Sigma D(\eta)\ d\eta(\omega).\]
Finally we obtain
\begin{equation}\label{eq:37}
\int_{\mathcal E_\sigma(\Sigma)}\chi_\eta(\cF)\left[\int_\Sigma \underline d_\nu(\pi\omega)-D(\eta)\ d\eta(\omega)\right]\ d\tau_\mu(\eta)=0.
\end{equation}
By \eqref{eq:31}, the difference inside the inner integral is non-negative for $\eta$ almost everywhere. Moreover $\chi_\eta(\cF)\geq -\log\gamma_2>0$. Therefore \eqref{eq:37} gives that
\begin{equation}\label{eq:38}
\boxed{\underline d_\nu(\pi\omega)=D(\eta)\qquad\text{for }\tau_\mu\text{ almost every }\eta\text{ and }\eta\text{ almost every }\omega.}
\end{equation}

\textbf{Step 3. Take the essential supremum.}
\par For every $t\in\R$, \eqref{eq:30} and \eqref{eq:38} yield
\begin{equation}\label{eq:40}
\begin{aligned}
\nu(\{x:\underline d_\nu(x)>t\})=\mu(\{\omega:\underline d_\nu(\pi\omega)>t\})=\int\eta(\{\omega:\underline d_\nu(\pi\omega)>t\})\ d\tau_\mu(\eta)\\
=\int\eta(\{\omega:D(\eta)>t\})\ d\tau_\mu(\eta)=\int\mathbbm{1}_{\{\eta:D(\eta)>t\}}\ d\tau_\mu(\eta)=\tau_\mu(\{\eta:D(\eta)>t\}).
\end{aligned}
\end{equation}
Hence the distribution of $\underline d_\nu(x)$ according to $\nu$ is the same as the distribution of $D(\eta)$ according to $\tau_\mu$. Therefore their essential suprema agree. \cite[Theorem~1.9.5(i)]{BSS23} yields that
\[\dimh(\nu)=\operatorname*{ess\,sup}_{x\sim\nu}\underline d_\nu(x)\]
which gives the claim.
\end{proof}

For completeness, we also establish the formula for lower Hausdorff-dimension. 
In this case, the essential supremum in Lemma~\ref{lem:1} is replaced by the essential infimum.

\begin{lem}\label{lem:3}Let $\mu$ be a shift-invariant probability measure on $\Sigma$ and let $\tau_\mu$ be its ergodic decomposition. If $\mathcal F\in\Theta_{\gamma_1,\gamma_2}(I)$, then
\[\underline{\dim}_\mathrm{H}(\Pi_{\mathcal F})_*\mu=\operatorname*{ess\,inf}_{\eta\sim\tau_\mu}\dimh(\Pi_{\mathcal F})_*\eta.\]
\end{lem}
\begin{proof}We use the notations from Lemma \ref{lem:1}. 
In \eqref{eq:40} we showed that the distribution of $\underline d_\nu(x)$ according to $\nu$ is the same as the distribution of $D(\eta)$ according to $\tau_\mu$. Therefore their essential infima agree. \cite[Lemma~3.1(1)]{HochmanShmerkin2012} gives that
\[\underline{\dim}_\mathrm{H}\,\nu=\operatorname{ess\,inf}_{x\sim\nu}{\underline d_\nu(x)},\]
which yields the claim.
\end{proof}

We are now ready to extend Theorem~\ref{thm:lsc-ergodic} to arbitrary shift-invariant probability measures. The essential supremum formula in Lemma~\ref{lem:1} allows us to pass from the ergodic components to the original measure. For projection entropy, we use the corresponding ergodic decomposition formula of Feng and Hu \cite[Theorem~2.2(ii)]{FengHu09}.

\begin{thm}\label{thm:lsc-hausdorff-non-erg}
Let $\mu$ be a shift-invariant Borel probability measure on $\Sigma$. Fix $0<\gamma_1<\gamma_2<1$. Let $\mathcal F,\mathcal F_n\in\Theta_{\gamma_1,\gamma_2}(I)$ and $\mathcal F_n\to\mathcal F$ in the $C^1$ norm. Then
\begin{equation}\label{eq:hausdorff-dimension-map11}
  \dimh(\Pi_{\mathcal F})_*\mu\leq\liminf_{n\to\infty}\dimh(\Pi_{\mathcal F_n})_*\mu,
\end{equation}
and
\begin{equation}\label{eq:hausdorff-dimension-map12}
  h_{\Pi_{\cF}}(\sigma,\mu)\leq\liminf_{n\to\infty}h_{\Pi_{\cF_n}}(\sigma,\mu).
\end{equation}
\end{thm}
\begin{proof}We prove \eqref{eq:hausdorff-dimension-map11} first. Let $\tau_\mu$ denote the ergodic decomposition of $\mu$. For an IFS $\cG$ and an ergodic measure $\eta$, set
\[D_\cG(\eta)=\dimh(\Pi_\cG)_*\eta,\qquad D_n=\dimh(\Pi_{\cF_n})_*\mu.\]
By Lemma \ref{lem:1}
\[D_{\cF_n}(\eta)\leq D_n\qquad\text{for }\tau_\mu\text{ almost every }\eta.\]
Here $\tau_\mu$ is independent of $n$, because the symbolic measure is fixed. Intersecting these countably many sets of full measure, we get a single set of full measure on which the inequality holds for every $n$. By Theorem \ref{thm:lsc-ergodic},
\[D_\cF(\eta)\leq\liminf_nD_{\cF_n}(\eta)\leq\liminf_nD_n.\]
Here the right hand side is independent of $\eta$. Taking the essential supremum on the left hand side, and applying Lemma \ref{lem:1} at $\cF$, we obtain
\[\dimh(\Pi_{\mathcal F})_*\mu\leq\liminf_nD_n=\liminf_n\dimh(\Pi_{\cF_n})_*\mu.\]

Now we prove \eqref{eq:hausdorff-dimension-map12}. \cite[Theorem~2.2(ii)]{FengHu09} yields that for every IFS $\cG$
\[
h_{\Pi_\cG}(\sigma,\mu)=\int_{\mathcal E_\sigma(\Sigma)} h_{\Pi_\cG}(\sigma,\eta)\ d\tau_\mu(\eta).
\]
Note that $\tau_\mu$ is independent of $\cG$, so it stays fixed when $\cG$ varies. By Theorem \ref{thm:lsc-ergodic} if $\eta$ is ergodic, then
\[h_{\Pi_{\cF}}(\sigma,\eta)\leq\liminf_{n\to\infty}h_{\Pi_{\cF_n}}(\sigma,\eta).\]
Integrating the inequality, and applying Fatou lemma give
\[h_{\Pi_\cF}(\sigma,\mu)=\int_{\mathcal E_\sigma(\Sigma)}h_{\Pi_{\cF}}(\sigma,\eta)\ d\tau_\mu(\eta) \leq \int_{\mathcal E_\sigma(\Sigma)}\liminf_{n\to\infty}h_{\Pi_{\cF_n}}(\sigma,\eta)\ d\tau_\mu(\eta)\]
\[\leq\liminf_{n\to\infty}\int_{\mathcal E_\sigma(\Sigma)}h_{\Pi_{\cF_n}}(\sigma,\eta)\ d\tau_\mu(\eta) = \liminf_{n\to\infty}h_{\Pi_{\cF_n}}(\sigma,\mu).\]
Fatou lemma is applicable because \cite[Theorem~2.2(i)]{FengHu09} gives that component projection entropies are non-negative.
\end{proof}

We next turn to entropy dimension. While the Hausdorff dimension of the projected measure is given by the essential supremum of the dimensions of the projected ergodic components, its entropy dimension is given by their average with respect to the ergodic decomposition.

\begin{lem}\label{lem:2}Let $\mu$ be a shift-invariant probability measure on $\Sigma$ and let $\tau_\mu$ be its ergodic decomposition. If $\mathcal F\in\Theta_{\gamma_1,\gamma_2}(I)$, then
\[\dime(\Pi_{\mathcal F})_*\mu=\int_{\mathcal E_\sigma(\Sigma)}\dime(\Pi_{\mathcal F})_*\eta\ d\tau_\mu(\eta).\]
\end{lem}
\begin{proof}Fix $\cF$, write $\pi=\Pi_\cF$ and $\nu=\pi_*\mu$ and set
\[D_\cF(\eta)=\dime\pi_*\eta=\dimh\pi_*\eta\qquad (\eta\in\mathcal E_\sigma(\Sigma)).\]
By \cite[Theorem~2.8]{GroegerHunt2013}, if a compactly supported probability measure $\nu$ on $\R$ has a local dimension $d_\nu(x)$ at $\nu$ almost every $x$, then its entropy dimension exists and
\[\dime\nu=\int d_\nu(x)\ d\nu(x).\]
\cite[Theorem~2.8]{FengHu09} gives the existence of $d_\nu(x)$ for $\nu$ almost every $x$ in the non-ergodic case as well. Using \eqref{eq:38} from the proof of Lemma \ref{lem:1}, we obtain
\[\dime\pi_*\mu=\int_\Sigma d_\nu(\pi \omega)\ d\mu(\omega)\]
\[=\int_{\mathcal E_\sigma(\Sigma)}\left[\int_\Sigma d_\nu(\pi \omega)\ d\eta(\omega)\right]\ d\tau_\mu(\eta)=\int_{\mathcal E_\sigma(\Sigma)}D_\cF(\eta)\ d\tau_\mu(\eta).\qedhere\]
\end{proof}

\begin{thm}\label{thm:lsc-entropy-non-erg}Let $\mu$ be a shift-invariant Borel probability measure on $\Sigma$. Fix $0<\gamma_1<\gamma_2<1$. Let $\mathcal F,\mathcal F_i\in\Theta_{\gamma_1,\gamma_2}(I)$ and $\mathcal F_i\to\mathcal F$ in the $C^1$ norm. Then
\begin{equation}\label{eq:hausdorff-dimension-map41}
  \dime(\Pi_{\mathcal F})_*\mu\leq\liminf_{i\to\infty}\dime(\Pi_{\mathcal F_i})_*\mu.
\end{equation}
\end{thm}
\begin{proof}We use the notations from Lemma \ref{lem:2}. Theorem \ref{thm:lsc-ergodic} gives that if $\eta$ is ergodic, then
\[D_\cF(\eta)\leq\liminf_iD_{\cF_i}(\eta).\]
As $\mu$ is fixed, the same ergodic decomposition $\tau_\mu$ occurs for every $i$. Applying Fatou lemma and Lemma \ref{lem:2}, we obtain 
\[\dime(\Pi_{\mathcal F})_*\mu=\int_{\mathcal E_\sigma(\Sigma)}D_\cF(\eta)\ d\tau_\mu(\eta)\]
\[\leq\int_{\mathcal E_\sigma(\Sigma)}\liminf_iD_{\cF_i}(\eta)\ d\tau_\mu(\eta)\]
\[\leq\liminf_i\int_{\mathcal E_\sigma(\Sigma)}D_{\cF_i}(\eta)\ d\tau_\mu(\eta)=\liminf_i\dime(\Pi_{\mathcal F_i})_*\mu.\]
The component dimensions are non-negative, hence Fatou lemma is applicable.
\end{proof}

The essential supremum and essential infimum formulas established in Lemmas~\ref{lem:1} and~\ref{lem:3} yield the following duality between Hausdorff dimension and lower Hausdorff dimension.

\begin{prp}\label{prp:1}Let $\mu$ be a shift-invariant Borel probability measure on $\Sigma$. If $\mathcal F\in\Theta_{\gamma_1,\gamma_2}(I)$, then
\[\dimlh(\Pi_{\mathcal F})_*\mu=\inf\limits_{\substack{\nu\in\cM_\sigma(\Sigma) \\ \nu\ll\mu}}\dimh(\Pi_{\mathcal F})_*\nu,\]
\[\dimh(\Pi_{\mathcal F})_*\mu=\sup\limits_{\substack{\nu\in\cM_\sigma(\Sigma) \\ \nu\ll\mu}}\dimlh(\Pi_{\mathcal F})_*\nu.\]
\end{prp}
\begin{proof}We prove the first formula in detail and indicate the modifications needed for the second.
\par Write $d=\dimlh(\Pi_{\mathcal F})_*\mu$. Absolute continuity $\nu\ll\mu$ gives that
\[d=\dimlh(\Pi_{\mathcal F})_*\mu\leq\dimlh(\Pi_{\mathcal F})_*\nu\leq\dimh(\Pi_{\mathcal F})_*\nu,\]
which yields
\[d\leq\inf\limits_{\substack{\nu\in\cM_\sigma(\Sigma) \\ \nu\ll\mu}}\dimh(\Pi_{\mathcal F})_*\nu.\]
To see the converse, fix $\varepsilon>0$. Let
\[A_\varepsilon=\{\eta\in\cE_\sigma(\Sigma):\dimh(\Pi_{\mathcal F})_*\eta<d+\varepsilon\}.\]
By Lemma \ref{lem:3}, $\tau_\mu(A_\varepsilon)>0$, where $\tau_\mu$ is the ergodic decomposition of $\mu$. Set
\[\nu_\varepsilon=\frac{1}{\tau_\mu(A_\varepsilon)}\int_{A_\varepsilon}\eta\ d\tau_\mu(\eta)=\frac{1}{\tau_\mu(A_\varepsilon)}\int_{\cE_\sigma(\Sigma)}\mathbbm{1}_{A_\varepsilon}(\eta)\cdot\eta\ d\tau_\mu(\eta).\]
Clearly $\nu_\varepsilon\in\cM_\sigma(\Sigma)$ and $\nu_\varepsilon\ll\mu$. It can be readily seen that the ergodic decomposition of $\nu_\varepsilon$ is
\[\tau_{\nu_\varepsilon}=\frac{\tau_\mu|_{A_\varepsilon}}{\tau_\mu(A_\varepsilon)}.\]
By Lemma \ref{lem:1}
\[\dimh(\Pi_{\mathcal F})_*\nu_\varepsilon=\esssup_{\eta\sim\tau_{\nu_\varepsilon}}\dimh(\Pi_{\mathcal F})_*\eta.\]
Clearly
\[\esssup_{\eta\sim\tau_{\nu_\varepsilon}}\dimh(\Pi_{\mathcal F})_*\eta\leq d+\varepsilon\]
holds, therefore we obtain that
\[\inf\limits_{\substack{\nu\in\cM_\sigma(\Sigma) \\ \nu\ll\mu}}\dimh(\Pi_{\mathcal F})_*\nu\leq d+\varepsilon.\]
As it holds for all $\varepsilon>0$, we get the claim.

\smallskip
The second formula follows analogously by taking
\[A_\varepsilon=\{\eta\in\cE_\sigma(\Sigma):\dimh(\Pi_{\mathcal F})_*\eta>\dimh(\Pi_{\mathcal F})_*\mu-\varepsilon\},\]
and interchanging the roles of Lemmas \ref{lem:1} and \ref{lem:3}.
\end{proof}

While both the Hausdorff dimension and the lower Hausdorff dimension of the projected measure are preserved under equivalence of the symbolic measures, the entropy dimension may vary. The following proposition shows that, whenever the two Hausdorff dimensions differ, the entropy dimension of the projection attains precisely all values in the open interval between them as the symbolic measure ranges over all equivalent shift-invariant probability measures.

\begin{prp}\label{prp:range}
Let $\mu$ be a shift-invariant Borel probability measure on $\Sigma$. Set
\[a=\dimlh(\Pi_{\mathcal F})_*\mu,\qquad b=\dimh(\Pi_{\mathcal F})_*\mu.\]
If $\mathcal F\in\Theta_{\gamma_1,\gamma_2}(I)$ and $a<b$, then
\[\{\dime(\Pi_{\mathcal F})_*\nu:\nu\in\cM_\sigma(\Sigma), \nu\sim\mu\}=(a,b),\]
where $\sim$ denotes the equivalence of measures.
In particular
\[\dimlh(\Pi_{\mathcal F})_*\mu=\inf\limits_{\substack{\nu\in\cM_\sigma(\Sigma) \\ \nu\sim\mu}}\dime(\Pi_{\mathcal F})_*\nu,\]
\[\dimh(\Pi_{\mathcal F})_*\mu=\sup\limits_{\substack{\nu\in\cM_\sigma(\Sigma) \\ \nu\sim\mu}}\dime(\Pi_{\mathcal F})_*\nu.\]
\end{prp}
\begin{proof}If $\nu\sim\mu$, then
\[\dimlh(\Pi_{\mathcal F})_*\nu=a,\qquad \dimh(\Pi_{\mathcal F})_*\nu=b.\]
Set $D(\eta)=\dime(\Pi_{\mathcal F})_*\eta$ for $\eta\in\cE_\sigma(\Sigma)$.
By Lemmas \ref{lem:1}, \ref{lem:3} and \ref{lem:2},
\[a=\essinf_{\eta\sim\tau_\nu}D(\eta),\]
\[\dime(\Pi_{\mathcal F})_*\nu=\int_{\cE_\sigma(\Sigma)}D(\eta)\ d\tau_\nu(\eta),\]
\[b=\esssup_{\eta\sim\tau_\nu}D(\eta),\]
where $\tau_\nu$ is the ergodic decomposition of $\nu$.
Because $a<b$, the function $D(\eta)$ cannot be $\tau_\nu$ almost everywhere constant, hence
\[a<\dime(\Pi_{\mathcal F})_*\nu<b.\]
Conversely, fix $c\in(a,b)$. By Lemmas \ref{lem:1}, \ref{lem:3} and \ref{lem:2},
\[\dimlh(\Pi_{\mathcal F})_*\nu\leq\dime(\Pi_{\mathcal F})_*\nu\leq\dimh(\Pi_{\mathcal F})_*\nu\quad(\nu\in\cM_\sigma(\Sigma)),\]
because the integral of a function with respect to a probability measure is between its essential infimum and essential supremum.
Thus for every shift-invariant $\nu\ll\mu$, we have
\[a\leq\dimlh(\Pi_{\mathcal F})_*\nu\leq\dime(\Pi_{\mathcal F})_*\nu\leq\dimh(\Pi_{\mathcal F})_*\nu\leq b.\]
Hence by Proposition \ref{prp:1}, we get
\[a=\inf\limits_{\substack{\nu\in\cM_\sigma(\Sigma) \\ \nu\ll\mu}}\dime(\Pi_{\mathcal F})_*\nu,\qquad
  b=\sup\limits_{\substack{\nu\in\cM_\sigma(\Sigma) \\ \nu\ll\mu}}\dime(\Pi_{\mathcal F})_*\nu.
\]
Then there are $\lambda_1,\lambda_2\in\cM_\sigma(\Sigma)$ such that $\lambda_1,\lambda_2\ll\mu$ and
\[\dime(\Pi_{\mathcal F})_*\lambda_1<c<\dime(\Pi_{\mathcal F})_*\lambda_2.\]
For $0<t<1$, let
\[\nu_{1,t}=(1-t)\lambda_1+t\mu,\qquad\nu_{2,t}=(1-t)\lambda_2+t\mu.\]
Clearly $\nu_{1,t},\nu_{2,t}\in\cM_\sigma(\Sigma)$ and $\nu_{1,t},\nu_{2,t}\sim\mu$. 
\par By the uniqueness of the ergodic decomposition,
\[\tau_{\nu_{i,t}}=(1-t)\tau_{\lambda_i}+t\tau_\mu\quad(i=1,2).\]
Hence Lemma \ref{lem:2} gives that the entropy dimension is affine, therefore
\[\dime(\Pi_{\mathcal F})_*\nu_{i,t}=(1-t)\dime(\Pi_{\mathcal F})_*\lambda_i+t\dime(\Pi_{\mathcal F})_*\mu\quad(i=1,2).\]
But then
\[\lim_{t\to 0^+}\dime(\Pi_{\mathcal F})_*\nu_{i,t}=\dime(\Pi_{\mathcal F})_*\lambda_i\quad(i=1,2)\]
yields that we can choose $\nu_1,\nu_2\in\cM_\sigma(\Sigma)$ such that $\nu_1,\nu_2\sim\mu$ and
\[\dime(\Pi_{\mathcal F})_*\nu_1<c<\dime(\Pi_{\mathcal F})_*\nu_2.\]
Now choose $t\in(0,1)$ such that
\[c=(1-t)\dime(\Pi_{\mathcal F})_*\nu_1+t\dime(\Pi_{\mathcal F})_*\nu_2.\]
Using again the affine property of entropy dimension, we obtain
\[c=\dime(\Pi_{\mathcal F})_*\bigl((1-t)\nu_1+t\nu_2\bigr).\]
As $(1-t)\nu_1+t\nu_2\in\cM_\sigma(\Sigma)$ and $(1-t)\nu_1+t\nu_2\sim\mu$, we get the claim.
\end{proof}

\section{Generic dimension formula on a residual subset of $\Theta_{0,1/2}(I)$}\label{sec:generic}

The following theorem extends \cite[Theorem~2.8]{LosoncziQB} in several directions. First, we consider arbitrary shift-invariant probability measures without assuming the quasi-Bernoulli property or ergodicity. Second, we obtain a single dense $G_\delta$ set of IFSs for which the dimension formulas hold simultaneously for every shift-invariant probability measure. Finally, we equip $\Theta_{0,1/2}(I)$ with the weaker product $C^1$ topology.

\begin{thm}\label{th:gen-dim-form}For $\cF\in\Theta_{0,1/2}(I)$ and $\eta\in\cE_\sigma(\Sigma)$ set
\[D_\cF(\eta)=\min\left\{1,\frac{h_\eta(\sigma)}{\chi_\eta(\cF)}\right\}.\]
Then there exists a dense $G_\delta$ subset $\cG$ of  $\Theta_{0,1/2}(I)$, equipped with the product $C^1$ topology, such that for every $\cF\in\cG$ and every $\sigma$-invariant measure $\mu$ on $\Sigma$, we get
\[\dimh(\Pi_\cF)_*\mu=\esssup_{\eta\sim\tau_\mu}D_\cF(\eta),\] 
\[\underline{\dim}_{\mathrm{H}}(\Pi_\cF)_*\mu=\essinf_{\eta\sim\tau_\mu}D_\cF(\eta),\] 
\[\dime(\Pi_\cF)_*\mu=\int_{\cE_\sigma(\Sigma)}D_\cF(\eta)\ d\tau_\mu,\]
where $\tau_\mu$ is the ergodic decomposition of $\mu$. 
\end{thm}
\begin{proof}We introduce some further shorthand notations.
\[X=\Theta_{0,1/2}(I),\qquad M=\cM_\sigma(\Sigma),\qquad E=\cE_\sigma(\Sigma).\]
Note that if we equip $M$ with the weak topology, then the resulting space is compact metrizable.

Set
\[\cG=\{\cF\in X:\dimh(\Pi_\cF)_*\eta=D_\cF(\eta)\text{ holds for every }\eta\in E\}.\]
We show that $\cG$ is a dense $G_\delta$ set.

\textbf{Step 1.}
Fix $\cF=(f_1,\dots,f_m)\in X$ and consider the translation family
\[\cF_\mathbf t=(f_1+t_1,\dots,f_m+t_m)\qquad(\mathbf t=(t_1,\dots,t_m)\in\R^m).\]
Because $f_i(I)\subset\inte(I)$, we have $\cF_{\mathbf t}\in X$ for all small $\mathbf t\in\R^m$. Clearly
\[\max_{i\ne j}||f'_i||_\infty+||f'_j||_\infty<1.\]
Therefore by \cite[Example~3.8 and Theorem~3.12(1)]{BSS2024} for almost every sufficiently small $\mathbf t$,
\[\dimh(\Pi_{\cF_{\mathbf t}})_*\eta=D_{\cF_{\mathbf t}}(\eta)\]
holds simultaneously for every $\eta\in E$.
\par Since $\cF_\mathbf t\to \cF$ in $C^1$ when $\mathbf t\to 0$, we get that $\cG$ is dense in $X$.

\textbf{Step 2.}
Set
\[R:X\times M\to\R,\qquad R(\cF,\mu)=h_\mu(\sigma)-h_{\Pi_\cF}(\sigma,\mu).\]
Remark \ref{rem:measurability} gives that $R$ is jointly upper semicontinuous on $\Theta_{\gamma_1,\gamma_2}\times M$ for $0<\gamma_1<\gamma_2<1$. But each $\cF\in X$ has a relative $C^1$ neighborhood in some $\Theta_{\gamma_1,\gamma_2}$ for some $0<\gamma_1<\gamma_2<1/2$ because $I$ is compact. Hence $R$ is jointly upper semicontinuous on $X\times M$ as well.

\textbf{Step 3.} Define
\begin{equation}\label{eq:72}
B(\cF,\mu)=\max\limits_{\substack{0\leq s\leq 1 \\ \alpha,\beta\in M \\ \mu=s\alpha+(1-s)\beta}}s\bigl(h_\alpha(\sigma)-\chi_\alpha(\cF)\bigr).
\end{equation}
Since the symbolic entropy is upper semicontinuous and the Lyapunov exponent is continuous, we obtain that
\[(s,\alpha,\beta)\longmapsto  s\bigl(h_\alpha(\sigma)-\chi_\alpha(\cF)\bigr)\]
is upper semicontinuous.
\par Furthermore
\[\bigl\{(s,\alpha,\beta)\in[0,1]\times M\times M:\mu=s\alpha+(1-s)\beta\bigr\}\]
is closed in the compact set $[0,1]\times M\times M$, thus compact. Hence the maximum is taken in \eqref{eq:72}. 
\par We show that $B$ is jointly upper semicontinuous. Let
\[\cF_i\to\cF,\qquad\mu_i\Rightarrow\mu.\]
We want to show that
\[\limsup_iB(\cF_i,\mu_i)\leq B(\cF,\mu).\]
Choosing a convergent subsequence to $\limsup_iB(\cF_i,\mu_i)$, and for convenience keeping the notation, we need to show 
\[\lim_iB(\cF_i,\mu_i)\leq B(\cF,\mu).\]
Now for each $i$, choose a maximizing triple, $s_i,\alpha_i,\beta_i$
\[\mu_i=s_i\alpha_i+(1-s_i)\beta_i,\qquad B(\cF_i,\mu_i)=s_i\bigl(h_{\alpha_i}(\sigma)-\chi_{\alpha_i}(\cF_i)\bigr).\]
Again switching to a suitable subsequence, we can assume that
\[s_i\to s,\qquad \alpha_i\Rightarrow\alpha,\qquad \beta_i\Rightarrow\beta,\]
which gives that
\[\mu=s\alpha+(1-s)\beta,\]
i.e. $(s,\alpha,\beta)$ is an admissible triple for $\mu$. Furthermore, because the symbolic entropy is upper semicontinuous and the Lyapunov exponent is continuous, we get
\[\lim_iB(\cF_i,\mu_i)=\lim_is_i\bigl(h_{\alpha_i}(\sigma)-\chi_{\alpha_i}(\cF_i)\bigr)\leq s\bigl(h_{\alpha}(\sigma)-\chi_{\alpha}(\cF)\bigr)\leq B(\cF,\mu),\]
where the last inequality follows from that $B(\cF,\mu)$ is a maximum.

\textbf{Step 4.} We show that
\begin{equation}\label{eq:73}
\cF\in\cG\Longleftrightarrow R(\cF,\mu)\leq B(\cF,\mu)\text{ for all }\mu\in M.
\end{equation}
First, let $\cF\in\cG$. By \cite[Theorem~2.8]{FengHu09}, for every $\eta\in E$
\[h_{\Pi_\cF}(\sigma,\eta)=\min\{h_\eta(\sigma),\chi_\eta(\cF)\}.\]
Hence
\[R(\cF,\eta)=\bigl(h_\eta(\sigma)-\chi_\eta(\cF)\bigr)_+,\]
where $x_+=\max\{0,x\}$. Both the symbolic entropy and the projection entropy satisfy the ergodic decomposition formula (see \cite[Theorem~8.4(ii)]{Walters82} and \cite[Theorem~2.2(ii)]{FengHu09}). Therefore
\[R(\cF,\mu)=\int_E h_\eta(\sigma)-h_{\Pi_\cF}(\sigma,\eta)\ d\tau_\mu(\eta)=\int_E\bigl(h_\eta(\sigma)-\chi_\eta(\cF)\bigr)_+\ d\tau_\mu(\eta),\]
where $\tau_\mu$ is the ergodic decomposition of $\mu$. Set
\[A=\{\eta\in E:h_\eta(\sigma)>\chi_\eta(\cF)\},\qquad s=\tau_\mu(A).\]
If $s\ne 0,1$, set
\[\alpha=\frac{1}{s}\int_A\eta\ d\tau_\mu(\eta)=\frac{1}{s}\int_E\mathbbm{1}_A(\eta)\cdot\eta\ d\tau_\mu(\eta),\]
\[\beta=\frac{1}{1-s}\int_{E-A}\eta\ d\tau_\mu(\eta)=\frac{1}{1-s}\int_E\mathbbm{1}_{E-A}(\eta)\cdot\eta\ d\tau_\mu(\eta).\]
Clearly $\alpha,\beta\in M$, and $\mu=s\alpha+(1-s)\beta$. We have
\[R(\cF,\mu)=\int_Ah_\eta(\sigma)-\chi_\eta(\cF)\ d\tau_\mu(\eta)=s\bigl(h_\alpha(\sigma)-\chi_\alpha(\cF)\bigr)\leq B(\cF,\mu).\]
It can be readily seen that the cases when $s=0,1$ also satisfy this inequality.
Conversely suppose that
\[R(\cF,\mu)\leq B(\cF,\mu)\text{ for all }\mu\in M.\]
If $\eta$ is ergodic, then $\eta$ is an extreme point of $M$, i.e. if $\eta=s\alpha+(1-s)\beta\ (0<s<1, \alpha,\beta\in M)$, then $\alpha=\beta=\eta$ (see \cite[Theorem~6.10(iii)]{Walters82}). Hence
\[B(\cF,\eta)=\bigl(h_\eta(\sigma)-\chi_\eta(\cF)\bigr)_+.\]
\par By \cite[Theorem~2.2(i) and Theorem~2.8]{FengHu09}
\[h_{\Pi_\cF}(\sigma,\eta)\leq\min\{h_\eta(\sigma),\chi_\eta(\cF)\}.\]
Then
\[R(\cF,\eta)=h_\eta(\sigma)-h_{\Pi_\cF}(\sigma,\eta)\geq\bigl(h_\eta(\sigma)-\chi_\eta(\cF)\bigr)_+=B(\cF,\eta),\]
therefore equality holds, which yields that
\[\dimh(\Pi_\cF)_*\eta=D_\cF(\eta)\]
which gives $\cF\in\cG$.

\textbf{Step 5.} By \eqref{eq:73}
\[X-\cG=\{\cF:\exists\mu\text{ such that }R(\cF,\mu)>B(\cF,\mu)\}=\mathrm{pr}_1\{(\cF,\mu):R(\cF,\mu)>B(\cF,\mu)\}.\]
Clearly
\[\{R>B\}=\bigcup_{q\in\mathbb{Q}}\{R\geq q\}\cap\{B<q\}.\]
We know that both $R, B$ are jointly upper semicontinuous, hence $\{R\geq q\}$ is closed and $\{B<q\}$ is open. But $X\times M$ is metrizable, thus an open set is $F_\sigma$. Therefore $\{R>B\}$ is $F_\sigma$ too.
\par Since $M$ is compact, the map
\[\mathrm{pr}_1:X\times M\to X\]
maps closed sets to closed sets, therefore $F_\sigma$ sets to $F_\sigma$ sets, showing that $\cG$ is $G_\delta$.

\textbf{Step 6.} Finally, fix $\cF\in \cG$ and $\mu\in M$. Since for every $\eta\in E$
\[\dime(\Pi_\cF)_*\eta=\dimh(\Pi_\cF)_*\eta=D_\cF(\eta),\]
the three formulas follow from Lemmas \ref{lem:1}, \ref{lem:3}, \ref{lem:2}, respectively.
\end{proof}

\begin{rem}
The set $\mathcal G$ in Theorem~\ref{th:gen-dim-form} is also a dense $G_\delta$ subset of $\Theta_{0,1/2}(I)$ equipped with the product $C^{1+\theta}$ topology. Indeed, since the $C^1$ topology is weaker than the $C^{1+\theta}$ topology, $\mathcal G$ is a $G_\delta$ set in the latter topology as well. Moreover, the translation perturbations used in the proof converge to the original IFS also in the product $C^{1+\theta}$ topology, which yields the density of $\mathcal G$ in this topology.
\end{rem}

\begin{cor}\label{cor:1}Using the notation of Theorem \ref{th:gen-dim-form},
there exists a dense $G_\delta$ subset $\cG$ of  $\Theta_{0,1/2}(I)$, equipped with the product $C^1$ topology, such that for every $\cF\in\cG$ and every $\sigma$-invariant ergodic measure $\mu$ on $\Sigma$, we get
\[\dimh(\Pi_\cF)_*\mu=\min\left\{1,\frac{h_\mu(\sigma)}{\chi_\mu(\cF)}\right\}.\tag*{\qed}\] 
\end{cor}

As an immediate consequence of the preceding corollary, we obtain a strengthening of the generic dimension formula for attractors established in \cite[Theorem~14.5.5]{BSS23}. While the latter result   is formulated in the product $C^{1+\theta}$ topology, we establish the corresponding genericity statement in the weaker product $C^1$ topology.

\begin{cor}For a dense $G_\delta$ subset $\cG$ of $\Theta_{0,1/2}(I)$ equipped with the product $C^1$ topology, we have
\[\dimh\Lambda_\cF=\min\{1,s(\cF)\}\qquad (\cF\in\cG),\]
where $s(\cF)$ is the unique solution of the Bowen equation.
\end{cor}
\begin{proof}Let $\cG$ be the dense $G_\delta$ set given by Corollary \ref{cor:1}. Fix $\cF\in\cG$. Set
\[\varphi_\cF(\omega)=\log|f'_{\omega_1}(\Pi_\cF(\sigma\omega))|.\]
Let $\mu_\cF$ be the unique shift-invariant Gibbs measure associated to the Hölder continuous potential $s(\cF)\varphi_\cF$. By the Bowen equation and the variational principle, we get
\[0=P(s(\cF)\varphi_\cF)=h_{\mu_\cF}(\sigma)-s(\cF)\chi_{\mu_\cF}(\cF).\]
Because $\mu_\cF$ is $\sigma$-invariant ergodic, Corollary \ref{cor:1} gives that
\[\dimh\Lambda_\cF\geq\dimh(\Pi_\cF)_*\mu_\cF=\min\left\{1,\frac{h_{\mu_\cF}(\sigma)}{\chi_{\mu_\cF}(\cF)}\right\}=\min\{1,s(\cF)\}.\]
The opposite inequality is given by \cite[Theorem~14.2.2]{BSS23}.
\end{proof}

\section*{Acknowledgments.}
I am grateful to professor Károly Simon, for his continuous support and encouragement throughout this research.


{\footnotesize

\noindent HUN-REN–BME Stochastics Research Group, Budapest University of Technology and Economics, Műegyetem rkp. 3, H-1111 Budapest, Hungary

\noindent Budapest Semesters in Mathematics College International, Bethlen Gábor tér 2, Budapest, Hungary

\noindent email: alosonczi2@gmail.com

}
\end{document}